\documentclass[a4paper,11pt,french, leqno]{amsart}
\usepackage[frenchb, english]{babel}
\usepackage{microtype} % Slightly tweak font spacing for aesthetics
\usepackage{lmodern}   % improved CM font
\usepackage[hmargin=3cm, vmargin=4cm]{geometry} % Document margins
\usepackage[hang, small,labelfont=bf,up,textfont=it,up]{caption} % Custom captions under/above floats in tables or figures
\usepackage{booktabs} % Horizontal rules in tables

\usepackage[shortlabels]{enumitem} % Customized lists
\setlist[itemize]{noitemsep} % Make itemize lists more compact\usepackage{amsmath, amsthm, amssymb}

\usepackage[utf8]{inputenc} 
\usepackage{comment}  
\usepackage{tikz}
\usepackage{tikz-cd}
\usepackage{geometry}
\usepackage{fancyhdr}
\usepackage{mathpazo}
\usepackage{fancybox}
\usepackage{mathrsfs}
\usepackage{dsfont}
\definecolor{violet}{rgb}{0.0,0.2,0.7}
\definecolor{rouge2}{rgb}{0.8,0.0,0.2}
\usepackage{listings}
\usepackage{color}
\definecolor{dkgreen}{rgb}{0,0.6,0}
\definecolor{gray}{rgb}{0.5,0.5,0.5}
\definecolor{mauve}{rgb}{0.58,0,0.82}
\usepackage{tikz}
\usepackage{empheq}
\usepackage{tikz-cd}
\usetikzlibrary{matrix,arrows,decorations.pathmorphing}
\usepackage{hyperref}
\numberwithin{equation}{section}
\usepackage{geometry}
\usepackage{booktabs}
\hypersetup{
    bookmarks=true,         % show bookmarks bar?
    unicode=false,          % non-Latin characters in Acrobatâs bookmarks
    pdftoolbar=true,        % show Acrobatâs toolbar?
    pdfmenubar=true,        % show Acrobatâs menu?
    pdffitwindow=false,     % window fit to page when opened
    pdfstartview={FitH},    % fits the width of the page to the window
    pdftitle={},    % title
    pdfauthor={},     % author
    colorlinks=true,       % false: boxed links; true: colored links
   linkcolor=rouge2,          % color of internal links
    citecolor=violet,        % color of links to bibliography
    filecolor=black,      % color of file links
    urlcolor=cyan}           % color of external links
\usepackage{ulem}

\newcommand{\Z}{\mathbb Z}
\newcommand{\Q}{\mathbb Q}
\newcommand{\R}{\mathbb R}
\newcommand{\C}{\mathbb C}
\newcommand{\tX}{\widetilde X}
\newcommand{\wX}{\widehat X}
\newcommand{\tD}{\widetilde D}
\newcommand{\tY}{\widetilde Y}
\newcommand{\tDe}{\widetilde \Delta}

\renewcommand{\P}{\mathbb P}
\newcommand{\cO}{\mathcal O}
\newcommand{\cF}{\mathcal F}

\newcommand{\wt}{\widetilde}
\newcommand{\wh}{\widehat}

\theoremstyle{plain}
\newtheorem{thm}{Theorem}[section]
\newtheorem{bigthm}{Theorem}

\newtheorem{prop}[thm]{Proposition}
\newtheorem{cor}[thm]{Corollary}
\newtheorem{lem}[thm]{Lemma}

\theoremstyle{definition}

\newtheorem{defi}[thm]{Definition}
\newtheorem{rem}[thm]{Remark}

\newtheorem{question}[thm]{Question}

\title{Irreducible log Calabi-Yau pairs}

\author{Henri Guenancia}
\address{Univ. Bordeaux, CNRS, Bordeaux INP, IMB, UMR 5251, F-33400 Talence, France}\email{henri.guenancia@math.cnrs.fr}

\begin{document}

\begin{abstract}
In this article, we are interested in log Calabi-Yau pairs $(X,D)$ with reduced boundary divisor $D$. We introduce a notion of irreducible pair in analogy with the classical case when $D=0$. We then investigate various geometric properties of such pairs, e.g. fundamental groups, rational connectedness, behavior under finite covers, slope stability of the logarithmic tangent bundle $T_X(-\log D)$, and then provide a variety of examples. Finally, we give an example of a pair $(X,D)$ with $X$ Fano and $\pi_1(X\setminus D)=\{1\}$  such that $T_X(-\log D)$ is not polystable.
\end{abstract}

\maketitle
\tableofcontents

\section{Introduction}

\subsection{Irreducible pairs with trivial log canonical bundle}
The decomposition theorem of Beauville-Bogomolov \cite{Bea83} states that any compact Kähler manifold with $c_1(X)=0\in H^2(X,\R)$ splits, possibly after a finite étale cover $X'\to X$, as a product
\[X'=T\times \prod_{i\in I} Y_i \times \prod_{j\in J} Z_j\]
where $T$ is a complex torus and the manifolds $Y_i$ (resp. $Z_j$) are called irreducible Calabi-Yau manifolds (resp. irreducible holomorphic symplectic manifolds)\footnote{There is no universally agreed upon terminology for these irreducible manifolds.}. The irreducible blocks $Y_i, Z_j$ of the decomposition are simply connected manifolds and they can be characterized either in terms of their algebra of holomorphic differential forms or in terms of the holonomy of any Kähler Ricci flat metric that they carry, and whose existence is guaranteed by Yau's theorem \cite{Yau78}. \\

In this article, we are interested in pairs $(X,D)$ with trivial log canonical bundle. More precisely, $X$ is a compact Kähler manifold, $D$ is a reduced divisor with simple normal crossings and $K_X+D\sim \cO_X$\footnote{It would be relevant to consider more general pairs $(X,D)$ such that $c_1(K_X+D)=0\in H^2(X,\R)$; it is known that the latter condition implies that $K_X+D$ is torsion if $X$ is projective \cite{CKP, Gongyo13} but to our knowledge the Kähler case remains open in general, see \cite{DO24} when $\dim X\le 3$}.  That is, $X\setminus D$ carries a non-vanishing holomorphic form of top degree having logarithmic poles along $D$. It is natural to wonder whether a suitable analogue of the Beauville-Bogomolov decomposition theorem could hold in the context of pairs $(X,D)$ with trivial log canonical bundle. Unfortunately, this turns out not to be the case. More precisely, \cite{BFPT} and \cite{CG25} exhibited examples of log smooth pairs $(X,D)$ with $K_X+D\sim \cO_X$ such that two distinct very general fibers of the Albanese map $X\to \mathrm{Alb}(X)$ (resp. the quasi-Albanese map $X\setminus D \to \mathrm{Alb}(X,D)$) are not isomorphic (resp. birational) to each other. Even worse: the logarithmic tangent bundle $T_X(-\log D)$ of these pairs is not polystable, even after performing some finite étale cover of $X\setminus D$. \\ 

Despite this negative result, there is still hope for finding {\it some} weaker structural result governing the geometry of pairs with trivial log canonical bundle. The task would be twofold. First, identify a good notion of irreducible pair and then describe how general pairs are made up of irreducible ones, e.g. via fibrations or finite covers. The goal of this article is to make progress towards the first step by proposing a notion of irreducible pair, providing an array of examples and describing some of their properties (fundamental group, stability of the logarithmic tangent bundle, behavior under finite covers or birational maps, etc.). We propose the following 
\begin{defi}
\label{defi intro}
Let $X$ be a compact Kähler manifold of dimension $n\ge 2$ and let $D\neq 0$ be a reduced divisor with simple normal crossings such that $K_X+D\sim \cO_X$. We say that the pair $(X,D)$ is
\begin{enumerate}[$\bullet$]
\item {\it Irreducible Calabi-Yau} (ICY for short) if we have
\[H^0(X, \Omega_X^{p}(\log D))=0, \quad \mbox{for any} \, \, p=1, \ldots, n-1.\]
\item {\it Irreducible holomorphic symplectic} (IHS for short) if  if $n=2m$ is even and there is a symplectic form $\sigma \in H^0(X, \Omega_X^{2}(\log D))$ such that 
\[\bigoplus_{p=0}^{2m} H^0(X, \Omega_X^{p}(\log D))=\mathbb C[\sigma].\]
\end{enumerate}
\end{defi}
\noindent
It is natural to also consider pairs $(X,D)$ with log canonical singularities, in which case the definition needs to be tweaked a little, see Definition~\ref{defi ICY IHS} for the details and Remark~\ref{rem proj}.(2) explaining what seems to be a discrepancy between Definition~\ref{defi intro} and Definition~\ref{defi ICY IHS}. 

\subsection{Properties and examples of ICY/IHS pairs}

A first set of properties of log smooth ICY and IHS pairs is provided by the following result, which is a combination of Proposition~\ref{proj}, Proposition~\ref{icy ihs stable}, Proposition~\ref{no inf rep} and Corollary~\ref{cor RC}. The latter results are actually stated for general log canonical pairs $(X,D)$, although item (i) needs to be adjusted a little if $X$ is not klt, see Proposition~\ref{proj} and Remark~\ref{rem proj} (i).

\begin{bigthm}
\label{thmA}
Let $(X,D)$ be a log smooth pair where $X$ is compact Kähler with  $D\neq 0$ reduced. Assume that $(X,D)$ is either an ICY or an IHS pair. Then
\begin{enumerate}[(i)]
\item $X$ is a rationally connected, projective algebraic manifold. In particular, $\pi_1(X)=\{1\}$.
\item There is no complex linear representation of $\pi_1(X\setminus D)$ with infinite image. 
\item Let $f:Y\to X$ be a finite cover, étale away from $D$. Set $\Delta:=f^{-1}(D)$. Then the pair $(Y,\Delta)$ is either ICY or IHS. 
\end{enumerate}
\end{bigthm}

Item $(i)$ follows from the stability of $T_X(-\log D)$ (see Theorem~\ref{thmC} below) and the analysis of the MRC fibration of $X$. Item $(ii)$ relies on Item $(iii)$ coupled with the recent results of \cite[Theorem~A]{CDY3} on the virtual nilpotency of the image of a complex representation of the fundamental group of a special quasi-projective variety. Actually, the very recent results \cite{JL26} and \cite{FS26} both imply that $\pi_1(X\setminus D)$ is finite, see Remark~\ref{rem finite}.\\

{\it Examples}. 

It is not difficult to construct ICY pairs, as one can take e.g. $X$ to be a Fano manifold carrying a {\it smooth} anticanonical divisor $D$ and then apply the elementary vanishing result \cite[Proposition~2.5]{CG25}. In the latter case, $D$ is ample, but one can also construct examples of ICY pairs $(X,D)$ where the boundary divisor satisfies $\kappa(D)=0$, see Section~\ref{ex ICY kappa zero}.  

An interesting and difficult question is whether a log Calabi-Yau pair admits a complete Kähler Ricci flat metric. In Section~\ref{KE or no KE}, we give examples of pairs which admit (resp. do not admit) such metrics.

On the other hand IHS pairs $(X,D)$ are harder to come up with, just like their boundary free analogues, i.e. irreducible holomorphic symplectic manifolds. One can still mimic Beauville's construction of $K3^{[n]}$ varieties, but this typically yields singular pairs. However, they can be desingularized in a crepant way to produce log smooth examples, see Section~\ref{ex IHS pairs} for detailed examples and further references.

Finally, unlike the case $D=0$, these classes of irreducible pairs are stable under suitable birational modifications, so that from one pair one can construct infinitely may new pairs which are birational to each other (say when $D$ has a least two components), see Lemma~\ref{finite covers}.\\

The following result allows to construct log smooth ICY pairs where $D$ need not be smooth anymore, cf Theorem~\ref{no p form}.
\begin{bigthm}
\label{thmB}
Let $(X,D=\sum_{i=1}^k D_i)$ be a log smooth projective pair with  $D \in |-K_X|$. Assume that the following two conditions are met:
\begin{enumerate}[(i)]
\item $c_1(D_1), \ldots, c_1(D_k)$ are independent in $H^2(X, \R)$.
\item For each $i=1, \ldots, k$, the divisor $D_i$ is ample. 
\end{enumerate}
Then $(X, D)$ is an ICY pair. 
\end{bigthm}

\noindent
Note that although Condition $(i)$ is necessary, Condition $(ii)$ is neither necessary nor sufficient, see Remark~\ref{cond 1 2}.
 
\subsection{Stability of the logarithmic tangent bundle}

When $X$ is a compact Kähler manifold with $c_1(X)=0$, it follows from Yau's theorem and the "easy" direction of the Kobayashi-Hitchin correspondence that $T_X$ is slope polystable with respect to any Kähler class. Moreover, one sees immediately from the decomposition theorem that $X$ is irreducible (i.e. either an ICY or an IHS manifold) if and only if for any finite étale cover $Y\to X$, the tangent bundle $T_Y$ is {\it stable} with respect to one (resp. any) Kähler class.

In the case of a log smooth pair $(X,D)$ with $K_X+D\sim \cO_X$, the logarithmic tangent bundle $T_X(-\log D)$ (or equivalently its dual $\Omega_X^1(\log D)$) is known to be semistable with respect to any Kähler class  \cite{CP15, CP2, GSS}, but it need not be polystable, as shown by \cite{BFPT} and \cite{CG25}. That being said, it still makes sense to ask if the pair analogue of ICY and IHS manifolds introduced above can be characterized by the {\it stability} of their logarithmic tangent bundle. This is the object of the following result, which is a combination of  Theorem~\ref{thm stable} and Theorem~\ref{thm dim 9}.

\begin{bigthm}
\label{thmC}
Let $(X,D)$ be a log smooth pair where $X$ is compact Kähler, $D$ is reduced and $K_X+D \sim \cO_X$.
\begin{enumerate}[(i)]
\item If $(X,D)$ is ICY or IHS, then $T_X(-\log D)$ is stable with respect to any Kähler class. 
\item It $T_X(-\log D)$ is stable with respect to some Kähler class and if $\dim X \le 9$, then $(X,D)$ is either an ICY or an IHS pair.
\end{enumerate}
\end{bigthm}
 Item $(i)$ can be generalized to log canonical pairs (see Theorem~\ref{thm lc stable}), but the proof becomes more involved than in the log smooth case. 
 
 Also, note that $(i)$ partially generalizes the stability result \cite[Theorem~3.6]{CG25} formulated for pairs $(X,D)$ where $D$ is smooth and ample, see Remark~\ref{comp CG}.
 
 \smallskip
 
 The restriction on the dimension in Item $(ii)$ may sound a bit baroque. It comes from our strategy of relying on the analysis of all possible holonomy groups associated to $T_X(-\log D)$ through classification results for semisimple algebraic groups, in line with e.g. \cite{BK08} or \cite{Dru16}. Here, the lack of a (good) complete Kähler Ricci flat metric on $X\setminus D$ makes our life much harder and we ended up using SageMath to perform the relevant computations from representation theory in dimension $6$ and higher (code available in Appendix~\ref{appendix code}). We refer to Remark~\ref{no dim 10} for a related discussion involving the limitations of our approach.

\subsection{A simply connected but non-polystable pair}
As discussed above, \cite{BFPT} and \cite{CG25} produced examples of log smooth pairs $(X,D)$ with trivial log canonical bundle such that $T_X(-\log D)$ is {\it not polystable}. This has to do with the Albanese (or quasi-Albanese) map of the pair: it automatically produces a trivial quotient of $T_X(-\log D)$ and the latter can be shown not have a section due e.g. to the varying moduli in the fibers of the map. One may wonder if the obstruction to polystability then only resides in the space $H^0(X, \Omega_X^1(\log D))$, or more generally in $\pi_1(X\setminus D)$. This turns out to be false, as shown by the following family of "minimal" examples, see Theorem~\ref{thm ex}. 
\begin{bigthm}
\label{thmD}
For any integer $n\ge 3$,  exists a log smooth projective pair $(X, D)$ with $\dim X=n$ and $K_X+D\sim \cO_X$ such that
\begin{enumerate}[(i)]
\item $X$ is Fano and $\pi_1(X\setminus D)=\{1\}$.  
\item $T_X(-\log D)$ is not polystable with respect to any Kähler class.
\end{enumerate}
\end{bigthm}

\noindent
Note that the lower bound on the dimension $n\ge 3$ is optimal, cf Remark~\ref{optimal}. 

\bigskip

\noindent
\textbf{Acknowledgements.} I would like to thank Mirko Mauri for suggesting the shape of the example considered in Section~\ref{ex non PS}, and Benoît Cadorel for very helpful discussions on special varieties in relation with Proposition~\ref{no inf rep}. I have also benefited from many insightful discussions with  Fabio Bernasconi, Stéphane Druel, Patrick Graf, Hajo Hein and Roberto Svaldi during the conception of this article. Finally, I am grateful to Olivier Taïbi for his precious help with SageMath.\\

\noindent
\textbf{AI use.} AI was used (exclusively) to do some preliminary computations of the tables of representations appearing in Section~\ref{sec ss}. The actual computations were eventually performed with SageMath and the code is provided in Appendix~\ref{appendix code}. \\

\noindent
\textbf{Funding.} The author is partially supported by the French Agence Nationale de la Recherche (ANR) under reference ANR-21-CE40-0010 (KARMAPOLIS).

 \section{Irreducible log Calabi-Yau pairs : definition, properties and examples}
 
 \subsection{Notations}
 Although we will every now and then deal with singular varieties (or pairs), our preferred setup will be the following.\\
 
 \noindent
  {\bf Main Setup.} Let $X$ be a compact Kähler manifold of dimension $n\ge 2$ and let $D=\sum_{i=1}^kD_i$ be a {\it non-empty} divisor with simple normal crossings such that $K_X+D \sim \cO_X$. We fix a Kähler class $\alpha\in H^2(X,\R)$.\\

Throughout the text, we will manipulate various types of {\it covers}, so let us now fix some terminology.

\begin{defi}
\label{cover}
Let $X$ be a normal complex variety, let $D$ be a reduced Weil divisor and let $f:Y\to X$ be a morphism from a normal variety $Y$.  Set $\Delta:=f^{-1}(D)$. We say that
\begin{enumerate}[(i)]
\item  $f$ is a cover if $f$ is finite and surjective.
\item $f$ is a Galois cover if there exists a finite group $G\subset \mathrm{Aut}(Y)$ such that $f$ is isomorphic to the quotient map $Y\to Y/G$. 
\item $f$ is quasi-étale if it is of relative dimension zero and étale in codimension one, i.e. there exists a closed analytic subset $Z\subset Y$ of codimension at least two such that $f|_{Y\setminus Z}:Y\setminus Z\to X$ is étale. 
\item $f$ is étale (resp. quasi-étale) away from $D$ if $f|_{Y\setminus \Delta}:Y\setminus \Delta\to X$ is étale (resp. quasi-étale). 
\end{enumerate}
We will sometimes use the notation $f:(Y,\Delta)\to (X,D)$ as a shortcut for $\Delta=f^{-1}(D)$. 
%We say that $f$ is {\it log étale} if $f$ is quasi-étale away from $D$, i.e. the codimension one component of the branch locus is included in $D$ (as a set). We will sometimes use the notation $f:(Y,\Delta)\to (X,D)$ as a shortcut for $\Delta=f^{-1}(D)$. 
\end{defi}

Note that if $f:Y\to X$ is a finite cover with $X$ smooth and $Y$ normal, then it follows from Nagata's purity of branch locus that $f$ is quasi-étale (resp. quasi-étale away from $D$) if and only if $f$ is étale (resp. étale away from $D$), which in turn is equivalent to having $K_Y=f^*K_X$ (resp. $K_Y+\Delta=f^*(K_X+D)$).

\subsection{A notion of irreducible log Calabi-Yau pairs}

In the main setup, we introduce the following definitions, inspired by \cite{GKP}. 

\begin{defi}
\label{defi ICY IHS}
Let $X$ be a compact normal Kähler variety of dimension $n\ge 2$ and let $D$ be a reduced Weil divisor. Assume that $(X,D)$ has log canonical singularities and that $K_X+D\sim \cO_X$. We say that the pair $(X,D)$ is
\begin{enumerate}
\item[(CY)] {\it Calabi-Yau} (CY for short) if we have
\[H^0(X, \Omega_X^{[p]}(\log D))=0, \quad \mbox{for any} \, \, p=1, \ldots, n-1.\]
\item[(ICY)] {\it Irreducible Calabi-Yau}  if for any finite quasi-étale cover $f:(Y,\Delta) \to (X,D)$, the pair $(Y,\Delta)$ is CY. 
\item[(HS)] {\it Holomorphic symplectic} (HS for short) if $n=2m$ is even and there is a symplectic form $\sigma \in H^0(X, \Omega_X^{[2]}(\log D))$ such that 
\[\bigoplus_{p=0}^{2m} H^0(X, \Omega_X^{[p]}(\log D))=\mathbb C[\sigma].\]
\item[(IHS)] {\it Irreducible holomorphic symplectic} if for any finite quasi-étale cover $f:(Y,\Delta) \to (X,D)$, the pair $(Y,\Delta)$ is HS.\end{enumerate}
\end{defi}

Using covers and special blow ups, it is classical to create new ICY or IHS pairs out of a given one. Moreover, if one starts with such a pair which is log smooth, the resulting new pairs have very mild singularities, as we recall in Appendix~\ref{app A}.\\

The following result shows that when $D\neq 0$, the underlying space $X$ of a CY or HS pair $(X,D)$ is projective as long as $X$ has rational singularities. Moreover, $X$ is simply connected.  

\begin{prop}
\label{proj}
Let $(X,D)$ be either a CY or a HS pair such that $D\neq 0$. If $X$ has klt singularities, then
\begin{enumerate}[(i)]
\item $X$ is projective algebraic. 
\item $ \pi_1(X)=\{1\}.$
\end{enumerate}
\end{prop}

\begin{rem} 
\label{rem proj}
Let us make a few comments on the proposition above. 
\begin{enumerate}
\item The proof of the proposition will show that, more generally (i.e. not assuming $X$ to be klt), any log resolution of singularities $\tX$ of $X$ is projective algebraic and simply connected.
%\item For the first item, one can slightly weaken the assumptions by replacing rational singularities by $1$-rational singularities, i.e. there exists a resolution of singularities $\pi :  \wt X\to X$ such that $R^1\pi_*\cO_{\wt X}=0$.
\item If $X$ is smooth, then $(ii)$ shows that the notions of CY and ICY pairs (resp. HS and IHS pairs) coincide. This is not true anymore if $X$ is singular (e.g. take $(X,D)$ to be the symmetric square of a given CY or HS log smooth pair). 
\item We will later see that $(ii)$ can be upgraded to $X$ being rationally connected, see Corollary~\ref{cor RC}.
\end{enumerate}
\end{rem}

\begin{proof}
Let $\pi:\wt X\to X$ be a log resolution of singularities; in particular $\wt X$ is Kähler. We claim that 
\begin{equation}
\label{no 2 forms}
H^2(\wt X, \cO_{\wt X})=0.
\end{equation}
Indeed, a non-zero holomorphic $2$-form on $\wt X$ naturally induces a non-zero reflexive $2$-form $\sigma\in H^0(X,\Omega_X^{[2]})$. We are done if $(X,D)$ is ICY. If $(X,D)$ is IHS, then $\sigma|_{X_{\rm reg}\setminus D}$ is symplectic. Denoting by $m_i\in \Z_{\ge 0}$ the order of vanishing of $\sigma^{\dim X/2}$ along $D_i$, we would get $K_X-\sum_{i\in I}m_i D_i \simeq \cO_X$, hence $\sum_{i\in I}(1+m_i)D_i \simeq \cO_X$, a contradiction to the assumption $D\neq 0$. This shows \eqref{no 2 forms}.

Kodaira's projectivity criterion shows that $\wt X$ is projective, hence $X$ is Moishezon. Applying \cite{Nam02} we infer that $X$ is projective, which proves the first part of the lemma.   

\medskip

For the second item, let $\tD$ be the strict transform of $D$ by the resolution $\pi$. By \cite{Takayama2003}, $\pi$ induces an isomorphism $\pi_1(\tX)\simeq \pi_1(X)$. Therefore it is enough to show that $ \pi_1(\tX)=\{1\}$. Our strategy is to appeal to \cite[Theorem~4.1]{Campana95}. More precisely, Campana's theorem will yield the desired result if one can show the following two things
\begin{equation}
\label{chi kappa}
\chi(\tX, \cO_{\tX})\neq 0, \quad \mbox{and} \quad \kappa^+(\tX) \le 0,
\end{equation}
where $\kappa^+(\tX):=\max \big\{\kappa(\det \cF), \cF\subset \Omega_{\tX}^p\big\}$, where $p>0$ is arbitrary and $\cF$ ranges among all possible subsheaves with positive rank. 

\smallskip
The first part of \eqref{chi kappa} goes as follows. First, it follows from \cite{GKKP} that $\pi$ induces an isomorphism 
\[\pi^{[*]}: H^0(X, \Omega^{[p]}_X(\log D)) \overset{\simeq}{\longrightarrow}H^0(\tX, \Omega^{p}_{\tX}(\log \tD))\]
for any integer $p$. Therefore, one has $h^0(\tX, \Omega_{\tX}^p)=0$ for any $p\ge 1$. Indeed, this is clear if $(X,D)$ is CY and it follows from the argument in the first part if $(X,D)$ is HS. In summary, we find
\[\chi(\tX, \cO_{\tX})=\sum_{p=0}^n (-1)^p h^0(\tX, \Omega_{\tX}^p)=1,\]
showing the first half of \eqref{chi kappa}.

\smallskip
Let us now get to the second half of \eqref{chi kappa}. We fix a non-zero subsheaf $\cF\subset \Omega_{\tX}^p$ for some $p\ge 1$ and we set $L:=\det \cF$, which is a subsheaf of $\Lambda^{r} \Omega_{\tX}^p \subset \Lambda^{r} \Omega_{\tX}^p(\log \tD) =: E$, where $r=\mathrm{rk}(\cF)$. By \cite{CP15, CP2, GSS}, the vector bundle $\Omega_{\tX}^p(\log \tD)$ is semistable with respect to any class of the form $\pi^*\alpha$ where $\alpha \in H^2(X, \R)$ is a Kähler class. In particular, the same holds for $E$, see \cite[Theorem~4.2]{GKP14}. We infer that
\[c_1(L) \cdot \pi^*\alpha^{n-1}\le 0.\]
This implies that any divisor $F\in |mL|$ for some $m\ge 1$ is supported on $\mathrm{Exc}(\pi)$. In particular, we find $\kappa(L)\le 0$, which shows \eqref{chi kappa}, and ends the proof of the proposition. 
\end{proof}

\subsection{Stability under ramified covers and applications}

The main result of this section is the following proposition, which says that the notions of ICY and IHS pairs are stable under finite covers that are allowed to ramify in codimension one along the boundary divisor. This result may sound surprising at first since the space of (logarithmic) holomorphic differential forms typically gets bigger under finite covers. 

\begin{prop}
\label{icy ihs stable}
Let $(X,D)$ be a log canonical ICY pair (resp. IHS pair) and let $f:(Y,\Delta) \to (X,D)$ be a finite cover, étale away from $D$. Then $(Y,\Delta)$ is ICY (resp. IHS). 
\end{prop}

\begin{rem}
We have seen in Proposition~\ref{proj} that if a pair $(X,D)$ is CY or HS and $X$ is smooth, then $\pi_1(X)=\{1\}$. However, $X\setminus D$ is {\it not} simply connected in general. Indeed $X=\P^n$ and $D$ a general hypersurface of degree $n+1$ yield an ICY pair such that the universal cover of $X\setminus D$ is induced by the degree $n+1$ cyclic cover relative to $D$. For an IHS example take similarly $S=\P^2$ and $D$ a general cubic and use Proposition~\ref{prop IHS} below. 
\end{rem}

Proposition~\ref{icy ihs stable} is a direct consequence of Lemma~\ref{no ram} below and the existence of a Galois closure (see e.g. \cite[Lemma~2.8]{CGGN}). 

\begin{lem}
\label{no ram}
Let $(X,D)$ be a log canonical pair with $X$ compact Kähler of dimension $n$, $D$ reduced and $K_X+D\sim \cO_X$. Let $f:(Y,\Delta)\to (X,D)$ be a finite Galois cover with $Y$ normal such that $f$ is étale away from $D$. There exists a factorization of $f$ into Galois covers
\[
\begin{tikzcd}
Y\arrow[rr, "f", bend left] \arrow[r,"p"] & Z \arrow[r, "q"] & X
\end{tikzcd}
\]
such that 
\begin{enumerate}[(i)]
\item The cover $q:Z\to X$ is {\it quasi-étale}.
 \item Given any $1\le k\le n$, the reflexive pull-back map induces an isomorphism
 \[ p^{[*]} : H^0(Z, \Omega_Z^{[k]}(\log q^{-1}(D))) \overset{\simeq}{\longrightarrow}H^0(Y, \Omega_Y^{[k]}(\log \Delta)).\]
 % and any $\sigma \in H^0(Y, \Omega_Y^{[k]}(\log \Delta))$, there exists a reflexive logarithmic differential form  
 %$\tau \in H^0(Z, \Omega_Z^{[k]}(\log q^{-1}(D)))$ such that $\sigma=p^{[*]}\tau$.
 \end{enumerate} 
\end{lem}

\begin{rem}
The same result holds (with the same proof) if we replace reflexive logarithmic differential form with arbitrary reflexive tensor bundles.
\end{rem}
\begin{proof}
Let $G=\mathrm{Gal}(f)$ and let $E$ be an irreducible component of $\Delta$. Assume there exists $g\in G$ such that $g$ acts trivially on $E$. Pick a general point $x\in E$ along with a set of holomorphic coordinates $(z_i)$ near $x$ such that $E=(z_1=0)$ in this chart. Set $V:=\Omega_Y^{[1]}(\log \Delta)_x$ which is an $n$-dimensional vector space generated by (the evaluation at $x$ of) $\frac{dz_1}{z_1}, dz_2, \ldots, dz_n$.  Without loss of generality, one can assume that the trivialization $\Omega$ of $K_Y+\Delta=f^*(K_X+D)$ at $x$ is given by $\Omega_x=\frac{dz_1}{z_1}\wedge dz_2 \wedge  \ldots\wedge dz_n$. The element $g\in G$ induces an element $g^*\in GL(V)$ such that 
\[\forall \, i=2, \cdots, n, \, \, g^*(dz_i)=dz_i \quad \mbox{and} \quad g^*\Big(\frac{dz_1}{z_1}\wedge dz_2 \wedge  \ldots\wedge dz_n\Big)=\frac{dz_1}{z_1}\wedge dz_2 \wedge  \ldots\wedge dz_n.\]
This is because $g|_E=\mathrm{Id}_E$ and $\Omega$ is the pullback by $f$ of a trivialization of $K_X+D$, hence it is $G$-invariant. Now the two conditions above imply that $g^*(\frac{dz_1}{z_1})=\frac{dz_1}{z_1}+\sum_{i=2}^n a_i dz_i$ for some $a_i\in \C$. Since $g^*$ has finite order, one must have $a_i=0$ for all $i$, hence 
\begin{equation}
\label{g trivial}
g^*=\mathrm{Id}_V.
\end{equation}
Set $W:=H^0(Y, \Omega_Y^{[k]}(\log \Delta))$. It follows from \eqref{g trivial} that for any $\sigma \in W$, we have $(g^{[*]}\sigma)_x=\sigma_x$. This this holds for any $x\in E$ general, we infer that $g^{[*]}\sigma-\sigma$ vanishes on $E$, hence it is a global section of $\Omega_Y^{[k]}(\log \Delta)\otimes \cO_Y(-E)$. But the latter sheaf is semistable of negative slope, hence we get
\begin{equation}
\label{g fixes}
g^{[*]}\sigma=\sigma.
\end{equation}
Let $H\vartriangleleft G$ be the normal subgroup of $G$ generated by all elements of $g$ acting trivially on some component of $\Delta$. Since \eqref{g fixes} holds for any form in $W$, it follows that $H$ acts trivially on $W$. 
We have a factorization of $f$ into two Galois covers
\[
\begin{tikzcd}
Y\arrow[rr, "f", bend left] \arrow[r,"p"] & Z:=Y/H \arrow[r, "q"] & X=Y/G
\end{tikzcd}
\]
The last observation shows that any $\sigma\in W$ descends to $Z$. It remains to see that $q$ is quasi-étale. It is enough to show that $q$ is étale over a general point of each component of $D$. This is a straightforward consequence of the fact that $H$ contains all elements in $G$ acting trivially on some component of $\Delta$.
\end{proof}

% Consider the branch locus $Z:=\mathrm{Branch}(p)\subset Y_U$. Since $\mathrm{codim}(Z)\ge 2$, the following holds. 
%
%Let $k=1, \ldots, \dim X$ and let $\sigma \in H^0(Y_U,\Omega_Y^{[k]}(\log \Delta))$ be a reflexive logarithmic differential. It induces automatically an orbifold logarithmic differential, in the sense that the pullback of $\sigma|_{Y_U\setminus Z}$ extends to an honest logarithmic differential for the pair $(Y_V, B)$. In particular, the residues of $\sigma$ along the components $\Delta_i$ of $\Delta$ are well-defined orbifold logarithmic differentials of degree $k-1$ for the pair $(\Delta_i, (\Delta-\Delta_i)|_{\Delta_i})$. 

\medskip

Proposition~\ref{icy ihs stable} allows us to appeal to a recent result of \cite{CDY3} showing that if $U$ is a quasi-projective variety which is special in the sense of Campana, then the image of any complex linear representation of $\pi_1(U)$ is virtually nilpotent. In the case of ICY and IHS pairs $(X,D)$, the absence of non-zero logarithmic $1$-forms on arbitrary finite étale covers of $X_{\rm reg} \setminus D$ yields the following finiteness result.

\begin{prop}
\label{no inf rep}
Let $(X,D)$ be a log canonical ICY pair (resp. IHS pair) and let 
\[\rho: \pi_1(X_{\rm reg}\setminus D)\to GL_N(\C)\] 
be a representation. Then $\rho$ has finite image. 
\end{prop}

\begin{rem}
The proof will apply more generally to pairs $(X,D)$ with zero augmented irregularity, i.e. such that $H^0(Y, \Omega^{[1]}_Y(\log \Delta))=0$ for any $(Y,\Delta)\to (X,D)$ finite quasi-étale cover.
\end{rem}

\begin{rem}
\label{rem finite}
The recent (independent) results \cite[Theorem~1.1]{JL26} and \cite[Theorem~1.3]{FS26} coupled with the (standard) arguments in the proof of Proposition~\ref{no inf rep} show that $\pi_1(X_{\rm reg}\setminus D)$ is actually finite.
\end{rem}

\begin{proof}
Set $U:=X_{\rm reg}\setminus D$ and consider $\pi: (\wt X, \wt D)\to (X,D)$ be a log resolution of $(X,D)$ with exceptional divisor $E$ and $\wt D:=\pi_*^{-1}D$ is the strict transform of $D$. One has
\[K_{\wt X}+\wt D+E=\sum_{i\in I} (a_i+1) E_i\]
where $a_i\ge -1$ is the discrepancy of $E_i$. In particular, $\kappa(\wt X, K_{\wt X}+\wt D+E)=0$ hence the  pair $(\wt X,\wt D+E)$ is special in the sense of Campana (see \cite[Definition~2.1]{CDY3}). Indeed, this follows from \cite[Theorem~4.2]{Campana04} whose assumptions are satisfied on some model thanks to \cite[Corollary~1.13]{Campana04}. Of course, one has $U \simeq \wt X\setminus(\wt D\cup E)$. 

There is a 1-1 correspondence between finite étale Galois covers $f^\circ:V\to U$ and surjective morphisms $\pi_1(U)\to F$ where $F$ is a finite group. Moreover, if such an $f^\circ$ is given, then $f^\circ$ can be uniquely extended to a finite Galois cover $f:(Y,\Delta)\to (X,D)$ which is quasi-étale away from $D$ and such that we have a diagram
\[
\begin{tikzcd}
\pi_1(V) \arrow[d, "f^\circ_*", swap] \arrow[r, "\simeq"] & \pi_1(Y_{\mathrm{reg}}\setminus \Delta) \arrow[d, dashed] \\
\pi_1(U) \arrow[r] &F
\end{tikzcd}
\]
where the induced map $\pi_1(V)\to F$ is trivial and the isomorphism on the top row follows from the fact that the complement of $f^{-1}(U)$ in $Y_{\rm reg}\setminus \Delta$ has codimension at least two. Moreover, the pair $(Y,\Delta)$ is still ICY or IHS thanks to Proposition~\ref{icy ihs stable}.

\smallskip

We use this remark to make the following reduction. First, thanks to \cite[Theorem~A]{CDY3}, the group $G:=\mathrm{Im}(\rho)$ is virtually nilpotent. That is, there exists a normal subgroup $H\subset G$ of finite index which is nilpotent. With the above notations, the kernel of the composite map $\pi_1(U)\to G\to G/H$ yields a finite cover $(Y,\Delta)\to (X,D)$, quasi-étale away from $D$ along with a surjective morphism
\[\pi_1(Y_{\rm reg}\setminus \Delta)\to H.\]
In other words, we can assume without loss of generality that $G$ is nilpotent. We do so from now on.

\medskip 

%Next, thanks to \cite{GKP}, there exists a finite cover $(Y,\Delta)\to (X,D)$, quasi-étale away from $D$ such that the inclusion $Y_{\rm reg}\setminus \Delta \to Y\setminus \Delta$ yields an isomorphism $\widehat \pi_1(Y_{\rm reg}\setminus \Delta)\to \widehat \pi_1(Y\setminus \Delta)$. Therefore, up to replacing $(X,D)$ by $(Y,\Delta)$, one can assume that $\rho$ extends to a representation
% \[\pi_1(X\setminus D)\to G\]
% where $G$ is nilpotent. 

Consider the series 
\[D^0G:=G, \quad D^{k}G=[D^{k-1}G, G].\]
By assumption, there exists a (minimal) number $\nu\ge 0$ such that $D^{\nu}G=\{1\}$. We will prove our statement by induction on $\nu$. The statement is clear if $\nu =0$ so one can assume $\nu \ge 1$. Write
\[1\to \Gamma \to G \to G^{\rm ab}\to 1\]
where $G^{\rm ab}=G/[G,G]$. It is not difficult to check that $D^{\nu-1}\Gamma=\{1\}$. Since $G^{\rm ab}$ is abelian, we have a factorization 
\[
\begin{tikzcd}
& H_1(U,\Z) \arrow[dr] & \\
\pi_1(U) \arrow[ur] \arrow[r] &G \arrow[r] &G^{\rm ab}
\end{tikzcd}
\]
Recall that Deligne's theorem \cite[Theorem~8.35(b)]{VoisinBook1} gives  a (non-canonical) isomorphism 
\[H^1(U,\C)\simeq H^0(\wt X, \Omega^1_{\wt X}(\log (\wt D+E)))\oplus H^1(\wt X, \cO_{\wt X})\]
and both summands are zero because $H^0(X, \Omega_X^{[1]}(\log D))=0$ since $(X,D)$ is ICY or IHS. In particular, $H_1(U,\Z)$ is a finite group and one can find a finite étale cover $V\to U$ such that the image of the induced representation $\pi_1(V)\to G$ lies in $\Gamma$. Induction then applies and the proof of the proposition is complete. 
\end{proof}

\section{Examples}
\subsection{An example of an ICY pair $(X,D)$ with $\kappa(D)=0$}
\label{ex ICY kappa zero}
Let $n\ge 3$ and let $f:X\to \P^n$ be the blow up of the intersection $Z:=A\cap B$ where $A$ (resp. $B$) is a general hypersurface of degree $n+1$ (resp. $n+2$). Let $D\subset X$ be the strict transform of $A$ and let $F\subset X$ be the exceptional divisor. 

\begin{prop}
\label{sing ICY}
In the setting above, we have
\begin{enumerate}[(i)]
\item The pair $(X,D)$ is an ICY pair.
\item $\pi_1(X\setminus D)=\{1\}.$  
\item $X\setminus D$ is not affine. 
\item The Kodaira dimension $\kappa(D)=\kappa(-K_X)$ is zero and $-D|_D$ is ample. 
\end{enumerate}
\end{prop}

\begin{proof}
We have $f^*A=D+F$ so that \[K_X+D=f^*K_{\P^n}+F+D=f^*(K_{\P^n}+A)=0.\] 
Next, we claim that 
\[H^0(X,\Omega_X^p(\log D))=0, \quad \mbox{for any } \, p=1, \ldots, n-1.\] 
First of all, we have $H^0(X,\Omega_X^p)=0$ since $X$ is birational to $\P^n$. Thanks to the residue exact sequence
\[0\to \Omega_X^p \to \Omega_X^p(\log D)\to \Omega^{p-1}_D\]
we have to check that $H^0(X,\Omega^1(\log D))=0$ and $H^0(D,\Omega_D^p)=0$ for any $p=1, \ldots, n-2$. The first identity is clear by the residue theorem since $D$ is smooth (the residue of any logarithmic one-form would have to be zero and the form should extend holomorphically to $X$). As for the second vanishing, we observe that the restriction $f_D:=f|_D:D\to A$ is isomorphic to the blow up of $A\cap B$ inside $A$, hence $f_D$ is an isomorphism. In particular, $h^0(D,\Omega_D^p)=h^0(A, \Omega_A^p)=h^0(\P^n, \Omega_{\P^n}^p)=0$ by Lefschetz hyperplane theorem.

\medskip 
Let us get to the claim 
\[-D|_D \, \, \mbox{is ample}.\]
Indeed, let $H$ be the class of a hyperplane in $\P^n$. The divisors $D$ and $F$ intersect transversely and an elementary computation shows that $D\cap F$ is connected and mapped isomorphically to $Z=A\cap B$ by $f_D$. Thus we have 
\[\cO_X(F)|_D\simeq \cO_D(D\cap F)\simeq f_D^*(\cO_A(Z))=f_D^*((n+2)H).\] 
This implies
\[ \cO_D(D)\simeq (f^*A-F)|_D\simeq f_D^*( (n+1)H-(n+2)H)=-f_D^*H\]
and the claim follows. In particular, $D$ can be contracted to a point hence $\kappa(D)=0$. 
\medskip

The contraction of $D$ yields a proper birational map $X\to Y$ where $Y$ has an isolated log canonical singularity (modeled on the cone over $D$) and $K_Y$ is trivial. In particular, we have $H^0(X\setminus D, \cO_X)\simeq H^0(Y\setminus \{pt\}, \cO_Y)\simeq \C$, and $X\setminus D$ is not affine. 

\medskip
Finally, let us show that $\pi_1(X\setminus D)$ is trivial. We first observe that the universal cover of $\mathbb P^n\setminus A$ is given by the cyclic covering of degree $n+1$ branched along $A$. Since $f^{-1}(A)=D\cup F$, we have that $X\setminus (D\cup F)\simeq\mathbb P^n\setminus A$ hence there is a surjection $\Z/(n+1)\Z\to \pi_1(X\setminus D)$ and every finite cover of $X\setminus (D\cup F)$ is ramified along $D\cup F$. This shows that $\pi_1(X\setminus D)$ is trivial, as desired.
\end{proof}

%By Nori theorem, the fundamental group of $X\setminus D$ is isomorphic to that of the $\C^*$-bundle $D^\times\to X$ (the total space of $\cO_X(D)$ minus the zero section), hence we have an exact sequence
%\[H_2(X,\Z)\to \Z\to \pi_1(X\setminus D)\to \pi_1(X)=1\]
%where the first map is given by $\gamma \mapsto c_1(D)\cap \gamma$. Now, recall that $F=\P(\cO_Z(A)\oplus \cO_Z(B))$ is a $\P^1$-bundle over $Z$ and that $D$ and $F$ meet transversely along $\P(\cO_Z(A)\oplus 0)\subset F$. Therefore, if $C$ is the class of the fiber of $F\to Z$, then $(D\cdot C)=1$. This implies that the map $H_2(X,\Z)\to \Z$ above is surjective, hence $\pi_1(X\setminus D)$ is trivial, as desired. 

\begin{rem}
The cyclic covering $Y\to \mathbb P^n$ of degree $n+1$ ramified along $A$ yields a finite cover $X'\to X$. But the latter is ramified along $f^*A=D+F$ and not just $D$. 
\end{rem}

\subsection{Log Calabi-Yau pairs with and without complete Ricci flat Kähler metrics}
\label{KE or no KE}
In this section, we provide examples of ICY pairs $(X,D)$ such that the complement $X\setminus D$ carries (resp. does not carry) a complete Kähler Ricci flat metric. 

\subsubsection{ICY pairs with complete CY metrics} 
We provide here three families of examples of ICY pairs bearing complete CY metrics. 

\medskip
$\bullet$ The simplest example consists in taking $X$ a Fano manifold of dimension $n\ge 2$ and $D\in |-K_X|$ a smooth divisor. The fact that $(X,D)$ is ICY can be checked easily (see e.g. \cite[Proposition~2.5]{CG25} or Theorem~\ref{no p form} below). The existence of a complete CY metric on $X\setminus D$ is due to Tian-Yau, see \cite{TY1}. \\

$\bullet$ The next example has a similar flavor with the one from Section~\ref{ex ICY kappa zero}. More precisely, consider the intersection $C=A\cap B$ of two general quartics in $\P^3$ and denote by $X:=\mathrm{Bl}_C\P^3$. It comes equipped with a Lefschetz pencil $f:X\to \P^1$ and it is elementary to check that $K_X+D=0$ if $D$ denotes any fiber of $f$. Arguing similarly to Proposition~\ref{sing ICY}, one can see that $\pi_1(X\setminus D)$ is  trivial. Assume that $D$ is a general fiber; it is isomorphic to a quartic surface and we have $\kappa(-K_X)=\kappa(\cO_X(D))=1$. By the residue theorem, we have $h^0(X,\Omega_X^1(\log D))=h^0(X,\Omega_X^1)=0$ and similarly, since $h^0(D, \Omega_D^1)=0$, we have $h^0(X,\Omega_X^2(\log D))=h^0(X,\Omega_X^2)=0$. Therefore, $(X,D)$ is an ICY pair. 

Since $A,B$ are general, it is classical that the singular fibers of $f$ have only (a single) node. Let $F$ be such a singular fiber; it is isomorphic to a singular quartic with canonical (quotient) singularities. Then $(X,F)$ is log canonical and one can argue as before to see that $\pi_1(X\setminus F)=1$ and $h^0(X, \Omega_X^{[1]}(\log F))= h^0(X,\Omega_X^{[2]}(\log F))=0$. Moreover, the complement $X\setminus F$ admits a complete Calabi-Yau metric with linear (hence minimal) volume growth by \cite{Liang26}.\\

$\bullet$ Let $X$ be a rational elliptic surface, i.e. it is the blow-up of $\P^2$ in the base points of a pencil of cubics. On can think of $X$ as given by $X=\{sF+tG=0\} \subset \P^1\times \P^2$ where $[s:t]\in \P^1$ and $F,G$ are general homogeneous polynomial of degree three in three variables. This description makes it easy to see that there exists an elliptic fibration $f:X\to \P^1$ and that $-K_X\sim f^*\cO_{\P^1}(1)$. Let $D:=f^{-1}(p)$ be an arbitary fiber of $f$. It was proved by Hein \cite{Hein12} that $X\setminus D$ carries a complete Kähler Ricci flat metric; moreover its asymptotics (and, in particular, its volume growth) depend on the type of singularity of $D$. We claim

\begin{lem}
The surface pair $(X,D)$ above is ICY. 
\end{lem}

\begin{proof}
Since $K_X+D\sim \cO_X$ and $\dim X=2$, it is enough to show that $H^0(X, \Omega_X^1(\log D))=0$. Since $X$ is birational to $\P^2$, we have $H^0(X,\Omega_X^1)=0$, hence by the residue theorem it is enough to show that the irreducible components $C_1, \ldots, C_k$ of $D$ are independent in $H^2(X,\R)$. So let us consider a relation
\begin{equation}
\label{relation}
\sum_{i=1}^k a_i C_i=0 \quad \mbox{in} \, H^2(X,\R).
\end{equation}
If $k=1$, then $a_1=0$ obviously. Without loss of generality, one can assume that $f$ is minimal so that we have $C_i^2=-2$ for all $i$ and $C_i\cdot C_j\in \{0,1,2\}$ whenever $i\neq j$, see \cite[Section~V.7]{BHPV}. If there exist indices $i,j$ such that $C_i\cdot C_j=2$, then necessarily $D=C_i+C_j$. Taking the intersection of \eqref{relation} with $C_i$, we get $a_i=a_j$ hence $a_i(C_i+C_j)=0$ and therefore $a_i=a_j=0$. Therefore, we can assume from now on that $C_i\cdot C_j \in \{0,1\}$ whenever $i\neq j$. We distinguish among all possible configurations as described by Kodaira's classification, cf {\it loc. cit}. 
\begin{enumerate}
\item Type $I_b$, $b\ge 1$. $D$ is a cycle of $\P^1$'s. Up to reordering the indices, we have $C_i\cdot C_j=1$ if $j\in \{i-1, i+1\}$ and $0$ otherwise for any $1\le i,j \le k$ (we set $C_{-1}=C_k$ and $C_{k+1}=C_1$). Then \eqref{relation} yields $a_i=\frac{1}{2}(a_{i-1}+a_{i+1})$ so that $a_i=a_1$ for all $i$ (e.g. consider $i$ such that $a_i$ is maximal). In particular, we get $a_1 \sum_{i=1}^k C_i=0$, hence $a_i=0$ for all $i$.  
\item Type $I_0^*$. Up to relabeling, we have $k=5$, and for any $i\neq j$, we have $C_i \cdot C_j=0$ unless $j=3$. The relation \eqref{relation} yields $a_i=\frac{1}{2} a_3$ for $i\neq 3$ and $a_3=\frac{1}{2}(a_1+a_2+a_3+a_4)$. Therefore $a_i=0$ for all $i$. 
\item Type $I_b^*$, $b=k-5\ge 1$. There are two pairs of $\P_1$'s $(C_1, C_2)$ and $(C_{k-1}, C_k)$ attached to a chain of $b+1$ $\P^1$'s $C_3, \ldots, C_{k-2}$. The relation \eqref{relation} yields
\begin{align*}
2a_1&=2a_2=a_3,  \quad 2a_k=2a_{k-1}=a_{k-2},\\
2a_3&=a_1+a_2+a_4, \quad 2a_{k-2}=a_{k-3}+a_{k-1}+a_k,\\
2a_i&=a_{i-1}+a_{i+1} \, (4\le i \le k-3).
\end{align*}
Combining the first two lines yields $a_3=a_4$ and $a_{k-3}=a_{k-2}$. Iterating with the last line, one gets $a_i=a_3$ for any $3\le i \le k-2$. In particular, the $a_i$ have all the same sign, which forces $a_i=0$ for all $i$ because of \eqref{relation}. 
\item Type $IV$. There are three $\P_1$'s meeting at a common point. The relation \eqref{relation} yields $a_i=\frac 12(a_{i-1}+a_{i+1}$ for all $i$ (one sets $C_{-1}=C_3$ and $C_4=C_1$. In particular, all $a_i$ are equal, hence they must vanish. 
\item Types $II^*$, $III^*$, $IV^*$. Using the same strategy as in the previous cases, one uses the relation \eqref{relation} to get a set of linear relations between the $a_i$'s which forces them to have the same sign, hence vanish. We leave the computations to the interested reader. 
\end{enumerate}
This ends the proof of the lemma. 
\end{proof}

\subsubsection{A log Calabi-Yau pair without any complete Kähler Ricci flat metric}
 Let $Y$ be a projective $K3$ surface and let $L$ be a primitive ample line bundle on $Y$. Set $X:=\mathbb P(L\oplus \cO_Y)$ which comes with a map $f:X\to Y$. Set $D:=D_0+D_\infty$ where $D_0=\P(0\oplus \cO_Y)$ and $D_\infty=\P(L\oplus 0)$. The $D_i$ are smooth connected disjoint hypersurfaces of $X$ isomorphic to $Y$ via $f$ and we have $K_X+D\simeq \cO_X$. 
 
 \begin{prop}
 Let $(X,D)$ be as above. Then there are no complete Kähler Ricci flat metrics on the  complement $X\setminus D$.
 \end{prop}
 
 \begin{proof}
 We first claim that $M:=X\setminus D$ is simply connected. Indeed, the exact sequence in homotopy for the $\C^*$-fiber bundle $M\to Y$ yields
 \[\pi_2(Y)\simeq H_2(Y,\Z)\overset{\delta}{\to} \pi_1(\C^*)\simeq \Z \to \pi_1(M)\to \pi_1(Y)=\{1\}\]
where the first map is given by $\gamma \mapsto \int_\gamma c_1(L)$. Since $L$ is primitive, Poincaré duality shows that $\delta$ is surjective, which shows the claim. 

Next, assume by contradiction that $M$ carries a complete Ricci flat Kähler metric. Since $M$ has two ends, Cheeger-Gromoll's splitting principle \cite{CG71} shows that one can isometrically split off a flat factor $M\simeq \R\times N$ for some Ricci flat complete manifold $N$. Let $v$ be the vector field generated by the $\R$ factor. Since the complex structure $J$ is parallel, the distribution $\langle v, Jv\rangle$ induces a parallel complex line bundle in $T_M$. Since $M$ is simply connected, the de Rham splitting theorem shows that $M$ further splits isometrically as $M\simeq \C \times Z$ where $Z$ is complete, simply connected Kähler Ricci flat. Necessarily, $Z$ would have two ends and we could iterate the process to find $M\simeq \C^3$, a contradiction.
\end{proof}

\begin{rem}
The example $(X,D)$ above is not ICY since $H^0(X,\Omega_X^2)\neq 0$ (the latter space contains the pull back of a trivialization of $K_Y$ by $f$). There is strong evidence to suggest that the example from Proposition~\ref{sing ICY} carries no complete Ricci flat Kähler metric. 
\end{rem}

\subsection{Examples of IHS pairs}
\label{ex IHS pairs}
Let $S$ be a smooth projective surface such that $-K_S$ is ample and there exists a smooth divisor $D\in |-K_S|$. 
%Denote by $\sigma$ a trivialisation of $K_S+D$.
One can tweak the construction of IHS manifolds of type $K3^{[n]}$ due to Beauville \cite{Bea83} to produce IHS pairs of dimension four out of pairs $(S,D)$ as above. This goes as follows. 

\smallskip
Let $X:=S\times S/\mathfrak S_2$ be the symmetric square of $S$ and let $p:S^2\to X$ be the quotient map. Let $\Delta\subset S^2$ be the diagonal of $S^2$ so that $X_{\rm sing}=p(\Delta)$. Next, set $D^2:=D\times S + S\times D$ and $D_X:=p(D^2)$. One has $K_{S^2}+D^2=p^*(K_X+D_X)=0$. Since $(S^2, D^2)$ is log smooth, it follows from \cite[Proposition~5.20]{KM} that $(X,D_X)$ has log canonical singularities. We have the following existence result.

\begin{prop}
\label{prop IHS}
Given $(S,D)$ as above, there exists a log smooth IHS pair $(\wX, D_{\wX}+E_X)$ of dimension four equipped with a log crepant birational map
\[\tau: (\wX, D_{\wX}+E_X)\longrightarrow (X, D_X), \]
i.e. $\tau^{-1}(D_X)=D_{\wX}+E_{\wX}$ and $K_{\wX}+D_{\wX}+E_X=\tau^*(K_X+D_X)=0$.
\end{prop} 

\begin{rem}
We work with fourfolds because in that case $(X,D_X)$ can be resolved explicitly in two blow ups. It is however possible to produce examples in arbitrary even dimensions using a desingularization result of Ran \cite{Ran16}, see also \cite[\textsection~4.1]{Harder}.
\end{rem}

\begin{proof} We divide the proof in three steps. 

\medskip

$\bullet$ {\it Singularities of the pair $(X,D_X)$.}
Locally analytically, identify $S^2$ with a neighborhood of $0$ in $\C^4$ with coordinates $(z_1, \ldots, z_4)$ so that the generator of $\mathfrak S_2$ sends $z_i$ to $z_{i+2}$ for $i=1, 2$. Without loss of generality, one can assume that $D^2$ is given by $(z_1z_3=0)$. 

Set 
\[u=z_1+z_3, v=z_2+z_4, w=(z_1-z_3)^2, t=(z_2-z_4)^2, z=(z_1-z_3)(z_2-z_4)\]
so that $\C^4/\mathfrak S_2$ is identified with $\mathrm{Spec}(\C[u,v,w,t,z]/(z^2-wt))\simeq \C^2\times Q$ where $Q\subset \C^3$ is the two-dimensional affine cone over a conic and $(z_1z_3=0)/\mathfrak S_2$ (that is, $D_X$) is given by $(u^2-w=0)$.  Let us consider the blow-up
$\pi:\mathrm{Bl}_{\C^2\times 0}(\C^2\times Q) \to \C^2\times Q$ with exceptional divisor $E_{\widetilde X}$ and let $D_{\widetilde X}$ be the strict transform of $D_X$ (which coincides with its total transform). Recall that
{\small
\[\mathrm{Bl}_{\C^2\times 0}(\C^2\times Q) \subset \{((u,v,w,t,z), [\lambda:\mu:\nu])\in \C^5\times \P^2; z^2=wt, \lambda t=\mu w, \lambda z=\nu w, \mu z = \nu t\}.\]
}
There are three charts to consider. 

$(i) \,\lambda =1$. The blow-up is isomorphic to $\C^4_{u,v,w,\nu}$ via the relations $\mu=\nu^2, t=\mu w, z=\nu w$ and we have $E_{\widetilde X}=(w=0)$ while $D_{\widetilde X}=(u^2-w=0)$, which is smooth. 

$(ii) \, \mu=1$. The blow-up is isomorphic to $\C^4_{u,v,t,\nu}$ via the relations $\lambda=\nu^2, w=\lambda t, z=\nu t$ and we have $E_{\widetilde X}=(t=0)$ while $D_{\widetilde X}=(u^2-\nu^2 t=0)$. In particular, the latter is singular with (reduced) singular locus given by $(u=\nu=0)$.

$(iii) \,\nu =1$. The blow-up is isomorphic to $\C^3_{u,v,z}\times \C^*_\lambda$ via the relations $\lambda\mu=1, w=\lambda z, t=\mu z$ and we have $E_{\widetilde X}=(z=0)$ while $D_{\widetilde X}=(u^2-\lambda z=0)$, which is smooth in this chart since $\lambda \neq 0$. 

\medskip
A classical computation then shows that $\pi$ is crepant, i.e. $K_{\mathrm{Bl}_{\C^2\times 0}(\C^2\times Q)}=\pi^*K_{\C^2\times Q}=0$. Next, in the the second chart $\mu=1$ where $D_{\widetilde X}$ is singular, one can further consider the blow up $\rho:\mathrm{Bl}_{u=\nu=0} \C^4\to \C^4$ with exceptional divisor $E_{\widehat X}$ (which is not the strict transform of $E_{\widetilde X}$)  and let $D_{\widehat X}$ be the strict transform of $D_{\widetilde X}$. An elementary computation shows that $E_{\widehat X}+D_{\widehat X}$ has simple normal crossings and $K_{\mathrm{Bl}_{u=\nu=0} \C^4}+E_{\widehat X}+D_{\widehat X}=\rho^*(K_{\C^4}+D_{\widetilde X})$. 

The local maps $\pi$ glue to a global proper birational crepant map $\widetilde X\to X$ with $\widetilde X$ smooth; more precisely, $\pi$ is just the blow-up of $X_{\rm sing}$. In particular, we get $K_{\tX}+D_{\widetilde X}=\pi^*(K_X+D_X)$. Similarly, one can consider the blow-up of the singular locus of $D_{\widetilde X}\subset \tX$ with its reduced (smooth) structure to get a global proper birational map $\rho: \widehat X\to \widetilde X$ with $\widehat X$ smooth, $E_{\widehat X}+D_{\widehat X}$ SNC and  
\[K_{\widehat X}+E_{\widehat X}+D_{\widehat X}=\rho^*(K_{\widetilde X}+D_{\widetilde X})=(\pi \circ \rho)^*(K_X+D_X)=0.\] In particular, $\tau:=\pi \circ \rho$ is a crepant log resolution of $(X,D_X)$. \\

$\bullet$ {\it $\widehat X$ is simply connected.} The quotient map $p:S^2\to X$ induces an étale cover $S^2\setminus \Delta \to X_{\rm reg}$. Since $\Delta$ has codimension two in $S^2$, we have $\pi_1(S^2\setminus \Delta)=\{1\}$ so that $S^2\setminus \Delta \to X_{\rm reg}$ is the universal cover of $X_{\rm reg}$. Therefore any (quasi-)étale cover of $X$ factors through $p$. Since $p$ is totally ramified along $X_{\rm sing}$, we infer that $\pi_1(X)=\{1\}$. Since $X$ has orbifold singularities, it follows from \cite{Takayama2003} that the map $\tau$ induces an isomorphism 
\begin{equation}
\label{pi 1 wX}
\pi_1(\widehat X)\simeq \pi_1(X)=\{1\}.
\end{equation}

$\bullet$ {\it Logarithmic differential forms on $(\widehat X, D_{\wX}+E_{\wX})$.}
\smallskip
Let $\sigma \in H^0(S, K_S+D)$ be a trivialization of $K_S+D$. The $\mathfrak S_2$-invariant logarithmic $2$-form $\sigma_{S^2}:=\mathrm{pr}_1^*\sigma+\mathrm{pr}_2^*\sigma$ on $S^2$ induces a symplectic reflexive logarithmic $2$-form $\sigma_X\in H^0(X, \Omega_X^{[2]}(\log D_X))$. We claim that 
\begin{equation}
\label{log poles}
\sigma_{\wX}:=\tau^{[*]}\sigma_X \in H^0(\wX, \Omega_{\wX}^2(\log(D_{\wX}+E_{\wX}))
\end{equation}
is a symplectic logarithmic two-form. We only need to check that $\sigma_{\wX}$ has at most logarithmic poles along $D_{\wX}+E_{\wX}$ and is holomorphic across the strict transform of $E_{\widetilde X}$. This is an immediate consequence of \cite{GKKP} since $(X,D_X)$ is log canonical with non-klt locus supported on $D_X$. One can also argue in the following more elementary way. 
Consider the diagram
 \[
 \begin{tikzcd}
 S^2 \arrow[d, "p", swap] & W \arrow[l, "\chi", swap] \arrow[d, "r"]\\
 X & \widehat X \arrow[l, "\tau"]
 \end{tikzcd}
 \]
where $W$ is the main component of the normalization of $S^2\times_X \wX$ and $r$ is finite. Since $(S^2, D^2)$ is log smooth, $\sigma_{S^2} \in H^0(S^2, \Omega^2_{S^2}(\log D^2))$ and $\chi^{-1}(D^2)\subset r^{-1}(D_{\wX}+E_{\wX})$, we have $r^{[*]}\tau^{[*]}\sigma_X=\chi^*\sigma_{S^2}\in H^0(W, \Omega_W^{[2]}(\log (r^{-1}(D_{\wX}+E_{\wX})))$ by item (2) in Lemma~\ref{finite covers} (see Remark~\ref{all bir}), and \eqref{log poles} follows. 

Next, if $\omega_{\wX} \in H^0(\wX, \Omega_{\wX}^k(\log(D_{\wX}+E_{\wX}))$ for some $k=1, 2, 3$, it descends via $\tau$ to an element $\omega_X\in H^0(X, \Omega_X^{[k]}(\log D_X))$ such that $p^{[*]}\omega_{X} \in H^0(S^2, \Omega^k_{S^2}(\log D^2))^{\mathfrak S_2}$. Recall that $H^0(S, \Omega_S^1(\log D))=0$ (e.g. combining the residue theorem and the simple connectedness of $S$) so that $\bigoplus_{k=0}^4 H^0(S^2, \Omega^k_{S^2}(\log D^2))^{\mathfrak S_2}=\C[\sigma_{S^2}]$, we infer from \eqref{log poles} that
\[\bigoplus_{k=0}^4 H^0(\wX, \Omega_{\wX}^k(\log(D_{\wX}+E_{\wX}))=\C[\sigma_{\wX}].\]
We infer from \eqref{pi 1 wX} and the above identity that $(\wX, D_{\wX}+E_{\wX})$ is an IHS pair, hence Proposition~\ref{prop IHS} is proved.
\end{proof}

 \section{A criterion for a pair to be ICY}

The main result of this section is a relatively simple criterion that guarantees that a log smooth pair $(X, D)$ is ICY.  Before we state it, let us give a necessary condition on the boundary divisor of such a pair.

\begin{lem}
\label{div ind}
Let $(X,D=\sum_{i=1}^kD_i)$ be a pair as in the Main Setup, which is either ICY or IHS. Then the classes $c_1(D_1), \ldots, c_1(D_k)$ are independent in $H^2(X,\R)$.
\end{lem}

\begin{proof}
First, since $X$ is simply connected by Proposition~\ref{proj},
 the first Chern class map $\mathrm{Pic}(X)\to H^2(X,\R)$ is injective. 
 %It is enough to show that $H^1(X,\cO_X)=0$ and $H^2(X,\Z)_{\rm tor}=0$. The first vanishing follows from the definition of ICY and IHS pairs. As for the second one, the universal coefficients theorem yields $H^2(X,\Z)_{\rm tor}\simeq H_1(X,\Z)_{\rm tor}$, and the latter group is finite. Since the kernel of natural surjective map $\pi_1(X)\to H_1(X,\Z)_{\rm tor}$ induces a finite étale cover of $X$ of cardinality $|H_1(X,\Z)_{\rm tor}|$, the claim follows from item (2) in Proposition~\ref{proj}. 
%Now we can prove the lemma. 
So if the $(c_1(D_i))_{i=1\dots k}$ are dependent in $H^2(X,\R)$, then so are they in $H^2(X,\Q)$, i.e. there exist some $a_i\in \Z$ such that $\sum a_i D_i$ is numerically trivial. By our first observation,  $\sum a_i D_i$ is actually linearly trivial, i.e. $\sum a_i D_i=\mathrm{div}(f)$ for some $f\in \C(X)$. But then $\frac{df}{f}$ is a non-zero element in $H^0(X,\Omega^1_X(\log D))$, contradicting our assumption.
\end{proof}

The main result of this section is the following criterion that ensures that a given pair $(X,D)$ is ICY. 
\begin{thm}
\label{no p form}
Let $(X,D)$ be a pair as in the Main Setup. Assume additionally that:
\begin{enumerate}[(i)]
\item The classes $c_1(D_1), \ldots, c_1(D_k)$ are independent in $H^2(X,\R)$.
\item For all $i=1, \ldots, k$, the divisor $D_i$ is ample. 
\end{enumerate}
Then the pair $(X,D)$ is ICY. Moreover, $\pi_1(X\setminus D)$ is finite.
\end{thm}

\begin{rem}[About Conditions $(i)$ and $(ii)$]
\label{cond 1 2}
 We would like to make the following remarks. 
\begin{enumerate}
\item Condition $(i)$ is necessary as we saw in Lemma~\ref{div ind} above. However, it is not sufficient, see e.g. the example in Section~\ref{ex non PS} and Remark~\ref{rem ind} together with Lemma~\ref{p forms}. 
\item Condition $(ii)$ is neither sufficient nor necessary. Indeed, take $X=\mathbb P^n$ with $D=\sum_{i=0}^{n}H_i$ where $H_i=(z_i=0)$. Then $T_X(-\log D)$ is trivial, hence there are plenty of non-zero logarithmic differential forms. Moreover, the example given in Proposition~\ref{sing ICY} shows that $D_i$ need not be ample for $(X,D)$ to be ICY. 
\end{enumerate}
\end{rem}

\begin{rem}
This statement can be compared to the vanishing result \cite[Proposition~2.5]{CG25} where Condition~2 is replaced by the "opposite" condition $D_i\sim D_1$ for all $i=2\ldots k$. 
\end{rem}

\begin{proof}
Since $X$ is smooth, it follows from item (2) in Proposition~\ref{proj} that one only needs to prove that $(X,D)$ is CY, i.e. $X$ carries no non-zero logarithmic forms of degree $p\neq 0,n$. 

We start with the case $p=1$ in arbitrary dimension $n\ge 2$. We have to show that $H^0(X, \Omega_X^1(\log D))=0$. If $\omega\in H^0(X, \Omega_X^1(\log D))$ has residues $a_i$ along $D_i$, we have $\sum_{i=1}^ka_i D_i \in H^2(X,\R)$ by the residue theorem. Therefore $\omega$ has to be holomorphic, i.e. $\omega \in H^0(X, \Omega_X^1)$. Since $\sum_{i=1}^kD_i$ is ample, then so is $-K_X$ hence $H^1(X,\cO_X)=0$ by Kodaira vanishing theorem, so that $\omega=0$.

\smallskip
We now argue by induction on the dimension $n\ge 2$. We need to show that the vanishing $H^0(X, \Omega_X^p(\log D))=0$ holds for any $p\neq 0,n$ assuming the result holds in dimension $n-1$. Given the above paragraph, one can assume $n\ge 3$ and $p\ge 2$. Recall the residue exact sequence 
\begin{equation}
\label{RES}
0 \longrightarrow \Omega_X^p \longrightarrow \Omega_X^p(\log D) \longrightarrow \bigoplus_{i=1}^k \Omega_{D_i}^{p-1}(\log (D-D_i)|_{D_i})
\end{equation}

If $k=1$, then the rightmost term is $\Omega_D^{p-1}$. By Lefschetz hyperplane section theorem, the restriction map $H^0(X,\Omega_X^{p-1})\to H^0(D,\Omega_D^{p-1})$ is an isomorphism (since $p-1\le n-2$). Therefore $H^0(D, \Omega_D^{p-1})=0$, hence $H^0(X,\Omega_X^p(\log D))=0$ as well. 

\smallskip
We can now assume that $k\ge 2$. For any $j\neq i$, the divisor $\Delta_j^{(i)}:={D_j}|_{D_i}$ is ample. To apply induction, we need to show that the family of divisors $(\Delta_j^{(i)})_{j\neq i}$ is free in $H^2(D_i,\R)$. Assume that we have a relation $\sum_{j\neq i} a_j \Delta_j^{(i)}=0$ in $H^2(D_i,\R)$. Then for any $\beta \in H^2(X,\R)$, we would have 
\[(\sum_{j\neq i} a_j D_j) \cdot D_i \cdot D_i^{n-3} \cdot \beta= 0.\]
Now, any $\alpha \in H^{2n-2}(X,\R)$ can be written as $D_i^{n-2}\cdot \beta$ for some $\beta \in H^2(X,\R)$ thanks to the hard Lefschetz theorem and the ampleness of $D_i$.  This shows that 
\[\forall \alpha \in H^{2n-2}(X,\R), \quad (\sum_{j\neq i} a_j D_j) \cdot \alpha= 0.\]
By Poincaré duality and the independence of $D_1, \ldots, D_k$, we infer $a_j=0$ for all $j\neq i$. That is, $(\Delta_j^{(i)})_{j\neq i}$ is free in $H^2(D_i,\R)$. By our induction assumption and since $n-2\ge p-1\ge 1$, we have \[\forall \, i=1, \ldots, k , \quad H^0(D_i, \Omega_{D_i}^{p-1}(\log (D-D_i)|_{D_i})=0.\] Since $X$ is Fano, we have $H^0(X, \Omega_X^p)=0$ as well, hence the residue exact sequence \eqref{RES} yields $H^0(X, \Omega_X^p(\log D))=0$, which proves the main part of the theorem.

It remains to prove that $\pi_1(X\setminus D)$ is finite. By Nori theorem \cite[Corollary~2.10]{Nori}, the fundamental group of $X\setminus D$ is isomorphic to that of the $(\C^*)^k$-bundle $E^\times\to X$, where $E=\oplus_{i=1}^k \cO_X(D_i)$ and $E^\times:=\{(v_1, \ldots, v_k)\in E; \,\forall i, v_i\neq 0\}$. Since $X$ is simply connected, the homotopy exact sequence for the fiber bundle $E^\times \to X$ becomes
\[H_2(X,\Z)\overset{\delta}{\to} \Z^k\to \pi_1(X\setminus D)\to 1\]
where $\delta(\gamma) = (c_1(D_1)\cap \gamma, \ldots, c_1(D_k)\cap \gamma)$. The fact that $\delta$ has finite cokernel is an direct consequence of the assumption $(i)$ on the $D_i$'s. This ends the proof of the theorem.

\end{proof}

%\bigskip
%We now consider a finite étale cover $f:(Y,\Delta)\to (X,D)$ and set $\Delta_i=f^{-1}(D_i)=f^*D_i$. Clearly, $\Delta_i$ is ample. We claim that $\Delta_1, \ldots, \Delta_k$ are independent in $H^2(Y,\C)$. Otherwise, there would be complex numbers $a_1, \ldots, a_k$ not all zero such that $\sum_{i=1}^k a_i \Delta_i=0$ in $H^2(Y,\C)$ hence for any $\alpha \in H^{2n-2}(X,\C)$ one would have 
%\[0=(\sum_{i=1}^k a_i f^*D_i)\cdot f^*\alpha = \mathrm{deg}(f) \, (\sum_{i=1}^k a_i D_i)\cdot \alpha.\]
%which contradicts the fact that $D_1, \ldots, D_k$ are independent in $H^2(X,\C)$. Therefore one can apply the first part to $(Y,\Delta)$ and conclude that $(X,D)$ is ICY. 

\section{Stability of the log tangent bundle of ICY and IHS pairs}

The main goal of this section is to show that for a log smooth pair $(X,D)$ which is either ICY or IHS, the logarithmic tangent bundle $T_X(-\log D)$ is stable with respect to any polarization. We will also give a generalization of that result for log canonical pairs $(X,D)$. Since the proof in the log smooth case is much less technical (and does not require projectivity of the pair at stake), we have chosen to separate the two statements and proofs. The last paragraph of this section is an application of that result towards rational connectedness of CY and HS pairs.

\smallskip
The following definition, which originates from \cite{GKP}, is a strengthening of the usual notion of slope stablity. 

\begin{defi}
\label{sstable}
Let $X$ be a normal compact Kähler variety and let $D$ be a reduced Weil divisor on $X$. Assume that $(X,D)$ has log canonical singularities and $K_X+D\sim \cO_X$. We say that the reflexive sheaf $T_X(-\log D)$ is 
\begin{enumerate}[$\bullet$]
\item {\it stable} if for any Kähler class $\alpha\in H^2(X,\R)$, $T_X(-\log D)$ is $\alpha$-stable. 
\item {\it strongly stable} if for any finite quasi-étale cover $f:(Y,\Delta)\to (X,D)$,  $T_Y(-\log \Delta)$ is stable. 
\end{enumerate}
\end{defi}

We will see in Lemma~\ref{ind pol} below for the log smooth case (resp. Equation~\eqref{wL tor} in the proof of Theorem~\ref{thm lc stable} in the lc case) that it is enough to check stability (resp. strong stability) with respect to a {\it single} Kähler class.

\subsection{The log smooth case}
The main result of this section is the following. 
\begin{thm}
\label{thm stable}
Let $(X,D)$ be a log smooth pair which is either ICY or IHS. Then $T_X(-\log D)$ is stable.
\end{thm}

\begin{rem}
\label{comp CG}
Theorem~\ref{thm stable} generalizes \cite[Theorem~3.6]{CG25} which shows the stability of $T_X(-\log D)$ with respect to $c_1(D)$ whenever $D$ is {\it smooth and ample}. In that case, $X$ is simply connected and carries no non-zero logarithmic forms of intermediate degree by \cite[Proposition~2.5]{CG25} or Theorem~\ref{no p form}. In particular, the proof below applies and is drastically simpler than the one in {\it loc. cit.} 

\noindent
However, one cannot recover the refined statement about the description of the polystable decomposition of tensors bundles as in \cite[Remark~3.7]{CG25} with our present arguments. E.g. it would be extremely valuable to know that $S^kT_X(-\log D)$ is stable for all integers $k\ge 1$ if $(X,D)$ is ICY or IHS, but this seems to be currently out of reach without  techniques involving Ricci flat Kähler metrics.  
\end{rem}

The proof of Theorem~\ref{thm stable} will rely on the following lemma. 

\begin{lem}
\label{ind pol}
Let $(X, D)$ be log smooth pair with $X$ compact Kähler of dimension $n$ and $K_X+D\sim \cO_X$ and let $\alpha\in H^2(X, \R)$ be a Kähler class. Let $\cF\subset \Omega_X^{[1]}(\log D)$ be a proper destabilizing subsheaf, i.e. $\mu_{\alpha}(\cF)=0$. Then $c_1(\cF)=0\in H^2(X,\R)$. 
\end{lem}

\begin{proof}
Let $\cF \subset \Omega_X^{[1]}(\log D)$ be a proper subsheaf satisfying $c_1(\cF)\cdot \alpha^{n-1}=0$. Since $\Omega_X^{[1]}(\log D)$ is semistable with respect to any Kähler class (see \cite{CP15,CP2,GSS}), we have for any $\beta\in H^{1,1}(X,\R)$ and $|t|\ll 1$ the inequality 
\[0 \ge c_1(\cF) \cdot (\alpha+t\beta)^{n-1} = (n-1)t \, c_1(\cF)\cdot \alpha^{n-2} \cdot \beta +O(t^2).\]
This yields $c_1(\cF)\cdot \alpha^{n-2}\cdot \beta=0$ for any $\beta\in H^{1,1}(X,\R)$, hence for any  $\beta\in H^{2}(X,\R)$ too, for type reasons. By the hard Lefschetz theorem, any class $ \gamma \in H^{2n-2}(X,\R)$ can be written as $\gamma = \alpha^{n-2}\cdot \beta$ for some $\beta \in H^2(X,\R)$. Therefore, we have $c_1(\cF)\cdot \gamma=0$ for any $ \gamma \in H^{2n-2}(X,\R)$. By Poincaré duality, this implies $c_1(\cF)=0\in H^2(X,\R)$, as claimed. 
\end{proof}

%\begin{lem}
%\label{lem stable}
%Let $(X, D)$ be an orbifold pair with $X$ compact of dimension $n$ and $K_X+D\sim \cO_X$. Assume that one of the two following properties are satisfied. 
%\begin{enumerate}
%\item For any finite quasi-étale cover $f:Y\to X$ and any integer $0<p<n$, we have 
%\[H^0(Y,\Omega_Y^{[p]}(\log f^*D))=0.\] 
%\item The exists an orbifold symplectic form $\sigma \in H^0(X, \Omega_X^{[2]}(\log D))$ and for any finite quasi-étale cover $f:Y\to X$, we have
%\[\bigoplus_{p=0}^n H^0(Y,\Omega_Y^{[p]}(\log f^*D))=\C[f^{[*]}\sigma].\] 
%\end{enumerate} 
%Then $T_X(-\log D)$ is stable.
%\end{lem}

Let us now give the proof of Theorem~\ref{thm stable}. 

\begin{proof}[Proof of Theorem~\ref{thm stable}]
Since $X$ is smooth and simply connected by item (2) in Proposition~\ref{proj}, it is enough to prove that $T_X(-\log D)$ is stable. We argue by contradiction and let $\cF\subset \Omega_X^{1}(\log D)$ be a destabilizing subsheaf of rank $p\neq 0,n$. Denote by $L:= (\Lambda^r\cF)^{**}$ the determinant of $\cF$; it is line bundle such that $c_1(L)=0\in H^2(X,\R)$ thanks to Lemma~\ref{ind pol}, hence $L\sim \cO_X$ since $\pi_1(X)=\{1\}$. Moreover, $L$ induces an injection of sheaves
\begin{equation}
\label{L inj}
0 \rightarrow L\rightarrow \Omega_X^{p}(\log D)
\end{equation}
hence it yields a non-zero element $\tau \in H^0(Y, \Omega^{p}_Y(\log f^*D))$. Given our assumptions, we must then have $p=2k$ even and $\tau=\lambda f^{*}\sigma^k$ for some $\lambda \neq 0$. For $y\in Y$ general, one can find coordinates $(z_i)$ such that $(f^*\cF)_y=\langle dz_1, \ldots, dz_p\rangle$ so that up to a constant, we have $\tau_y = dz_1\wedge\ldots \wedge dz_p$. Now, since $f^{[*]}\sigma$ is symplectic, any vector $v\in T_{Y,y}$ such that $i_v\sigma^k=0$ satisfies $v=0$. We apply this to $v=\frac{\partial}{\partial z_{p+1}}$ to get the desired contradiction.
 \end{proof}

% Given the definition of ICY and IHS pairs, it is enough to prove that $T_X(-\log D)$ is stable (see also ). We argue by contradiction and let $\cF\subset \Omega_X^{1}(\log D)$ be a destabilizing subsheaf of rank $p\neq 0,n$. Denote by $L:= (\Lambda^r\cF)^{**}$ the determinant of $\cF$; it is line bundle such that $c_1(L)=0\in H^2(X,\R)$ thanks to Lemma~\ref{ind pol}. Moreover, we have an injection of sheaves
%\begin{equation}
%\label{L inj}
%0 \rightarrow L\rightarrow \Omega_X^{p}(\log D)
%\end{equation}
%
%\noindent
%We claim that there exists a finite étale cover $f:Y\to X$ such that 
%\begin{equation}
%\label{torsion}
%f^{*}L\simeq \cO_Y.
%\end{equation} 
%Since $H^1(X,\cO_X)\simeq\overline{H^0(X,\Omega_X^{1})}=0$, the "integral" first Chern class map $c_1^{\mathbb Z}:\mathrm{Pic}(X)\to H^2(X, \Z)$ is injective and $c_1^{\Z}(L)\in H^2(X,\Z)_{\rm tor}$. In particular, $L$ is torsion. The existence of $f$ such that \eqref{torsion} holds now follows from \cite[Lemma~2.53]{KM}. 

\subsection{The log canonical case}

In this section we give a generalization of Theorem~\ref{thm stable} for {\it projective} log canonical pairs. The use of hard Lefschetz theorem in the log smooth case is replaced by the generalization to pairs, due to Campana and P\u{a}un \cite{CP19}, of Miyaoka's generic semipositivity theorem.  
\begin{thm}
\label{thm lc stable}
Let $(X, D)$ be a log canonical pair. If $(X,D)$ is either ICY or IHS, then $T_X(-\log D)$ is strongly stable. 
\end{thm} 

%\begin{rem} We would like to make a couple of remarks on the projectivity assumption. 
%\begin{enumerate}
%\item Projectivity can be removed if $X$ has rational singularities, see Proposition~\ref{proj}. 
%\item Projectivity is used in the proof through the crucial use of a fundamental result of Campana-P\u{a}un \cite{CP19}, which is not yet available  (see \cite{OuKpsef} and \cite[Theorem~1.4]{CP25} for related results in the case where $D=0$). 
%\item The theorem yields (strong) stability with respect to any Kähler class and not just rational ones.
%\end{enumerate}
%\end{rem}

\begin{proof}
It is enough to show if $(X,D)$ is ICY or IHS, then $T_X(-\log D)$ is stable. 
Let $\cF\subset \Omega_X^{[1]}(\log D)$ be a coherent subsheaf of rank $p\neq 0,n$ such that $c_1(\cF)\cdot \alpha^{n-1}=0$ for some Kähler class $\alpha=[\omega] \in H^2(X,\R)$. Fix a log resolution $\pi:\wt X\to X$. Thanks to Proposition~\ref{proj} (see item $(i)$ in Remark~\ref{rem proj}), we know that $\wt X$ is Kähler and simply connected. 

%One of the technical issues to deal with stems from the fact that $\det \cF$ need not be $\Q$-Cartier. Therefore, we consider a tower of birational modifications
%\[
%\begin{tikzcd}
%\widetilde X \arrow[r, "\rho"] \arrow[rr, "\pi", bend left] & \widehat X \arrow[r, "\nu"] & X
%\end{tikzcd}
%\]
%where $\nu$ is a $\Q$-factorialization (hence it is a small modification) and $\pi$ is a log resolution of $(X,D)$. We set $\widehat D:=\nu^*D$ and 

Define $\widetilde D$ by the formula
\[K_{\wt X}+\wt D=\pi^*(K_X+D)+\sum_{a_i>-1}a_iE_i\]
where the $E:=\sum_{i\in i} E_i$ is the exceptional divisor of $\pi$. Since $K_X+D$ is Cartier, we have $\sum_{a_i>-1}a_iE_i=\sum_{a_i\ge 0}a_iE_i$ hence the latter is  effective. In particular, $K_{\wt X}+\wt D$ is effective, hence pseudoeffective too. Note that the reduced divisor $\wt D$ might have $\pi$-exceptional components. 

\smallskip

%We denote by $\wh \cF:=\nu^{[*]}\cF$, which is naturally a coherent subsheaf of $\Omega_{\wh X}^{[1]}(\log \wh D)$ since $\nu$ is an isomorphism in codimension one. We also set $\wh L:=\det (\wh \cF^*)$; this is a $\Q$-line bundle (since $\wh X$ is $\Q$-factorial) which comes equipped with an injection
%\begin{equation}
%\label{wL}
%\wh L^*\longrightarrow \Omega_{\wh X}^{[p]}(\log \wh D).
%\end{equation}
%
%We claim that
%\begin{equation}
%\label{detQ 0}
%c_1(\wh L)=0 \in H^2(\wh X, \R).
%\end{equation}
%
%In order to prove the claim, we first need to work on the log resolution $\wt X$. 
Consider the coherent sheaf $\pi^*\cF|_{\wt X\setminus E}$ on $\wt X\setminus E$. It can be extended to a saturated coherent subsheaf $\wt \cF\subset  \Omega_{\wt X}^1(\log \pi^{-1}_*D) \subset \Omega_{\wt X}^1(\log \wt D)$ satisfying $c_1(\wt \cF)\cdot \pi^*\alpha^{n-1}=0$.  Let $\wt L:= \det(\wt \cF^*)$, which also satisfies $c_1(\wt L)\cdot \pi^*\alpha^{n-1}=0$. Thanks to \cite[Theorem~1.2]{CP19}, $\wt L$ is pseudoeffective. Let $T\in c_1(\wt L)$ be a closed positive $(1,1)$-current. 
Since 
\[0=c_1(\wt L) \cdot \pi^*\alpha^{n-1}=\int_{\wt X} \wh T \wedge \pi^*\omega^{n-1}\]
we infer $\wh T|_{\wt X\setminus E}\equiv 0$. By the support theorem, there exist $b_i\in \R_+$ such that $T=\sum_i b_i [E_i]$. Since $c_1(\wt L)$ is rational and the classes $c_1(E_i)$ are independent, we have $b_i\in \Q_+$.  Choose $m\in \Z_{>0}$ such that $mb_i\in \Z$ for all $i$.
Since $\wt X$ is simply connected, the map $c_1:\mathrm{Pic}(X)\to H^2(X,\Q)$ is injective. Therefore we have $\wt L^{\otimes m}\simeq \cO_{\wt X}(\sum_i mb_i E_i)$. It follows that the line bundle $\wt L^{\otimes m}|_{\wt X\setminus E}$ is trivial. Therefore,  $L:=\det \cF$ is $\Q$-Cartier and torsion, i.e.
%By Lemma~\ref{support} below, this implies that $\wh T\equiv 0$, hence \eqref{detQ 0} follows. 
%Now we have $\wt L=\rho^*\wh L+F$ for some $\Q$-divisor $F$ supported on $E$. Thanks to Lemma~\ref{descent} below, there exists a positive $(1,1)$-current $\widehat T\in c_1(\wh L)$ with local potentials.
%\smallskip
%Next, we claim that the $\Q$-line bundle $\wh L$ is torsion, i.e.
\begin{equation}
\label{wL tor}
\exists m \ge 1; \quad  L^{[m]} \simeq \cO_{ X}.
\end{equation}

%Indeed, since $\rho_*\cO_{\wt X}=\cO_{\wh X}$, the Leray spectral sequence yields an injection 
% \begin{equation}
%\label{H1 inj}
%H^1(\wh X, \cO_{\wh X}) \hookrightarrow H^1(\wt X, \cO_{\wt X}).
%\end{equation}
%Now since $\wt X$ is smooth projective, we have $H^1(\wt X, \cO_{\wt X})\simeq H^0(\wt X, \Omega_{\wt X}^1)$. If $\wt a \in H^0(\wt X, \Omega_{\wt X}^1)$, then $\wt a|_{\wt X \setminus \mathrm{Exc}(\pi)}$ induces via $\pi$ an element $a \in H^0(X,\Omega_X^{[1]})$, but the latter space vanishes by assumption. Therefore, we get $H^0(\wt X, \Omega_{\wt X}^1)=H^1(\wt X, \cO_{\wt X})=0$. Thanks to \eqref{H1 inj}, this implies the vanishing  $H^1(\wh X, \cO_{\wh X})=0$. In particular, the integral first Chern class map $\mathrm{Pic}(\wh X)\to H^2(\wh X, \Z)$ is injective. Combined with \eqref{detQ 0}, this implies \eqref{wL tor}.

Given \eqref{wL tor}, there exists a finite quasi-étale cover $ f :  Y \to  X$ with $ Y$ normal, such that $ f^{[*]} L\simeq \cO_{ Y}$, see \cite[Lemma~2.53]{KM}. In particular, $ f$ induces a non-zero map 
\begin{equation}
\label{section 2}
\cO_{ Y}\to \Omega_{ Y}^{[p]}(\log  f^*  D).
\end{equation} 
%The Stein factorization of $\nu \circ \wh f$ gives us a commutative diagram
%\[
%\begin{tikzcd}
%\wh Y \arrow[r, "\mu"] \arrow[d, "\wh f", swap] & Y \arrow[d, "f"]\\
%\wh X \arrow[r, "\nu"] & X
%\end{tikzcd}
%\]
%where $Y$ is normal, $f$ is finite quasi-étale and $\mu$ is birational and small. In particular, we get from \eqref{section 2} the non-vanishing
%\[H^0(Y, \Omega_Y^{[p]}(\log f^*D)) \simeq H^0(\wh Y, \Omega_{\wh Y}^{[p]}(\log \wh f^* \wh D)) \neq 0.\]
In particular, $(X, D)$ cannot be an ICY pair. If it were an IHS pair, then the same argument as the one given at the end of the proof of Theorem~\ref{thm stable} would provide the desired contradiction. The theorem is now proved.
\end{proof}

\subsection{Behavior of strong stability under ramified covers}
The goal of this section is to show the following result, which should be thought of as an analogue of Proposition~\ref{icy ihs stable}.

\begin{prop}
\label{sstable inv finite}
Let $(X,D)$ be a log canonical pair with $X$ compact Kähler and $D$ reduced such that $K_X+D\sim_\Q 0$. Assume that $T_X(-\log D)$ is strongly stable and let $f:(Y,\Delta)\to (X,D)$ be a finite cover, étale outside $D$. Then $T_Y(-\log \Delta)$ is stable. 
\end{prop}

\begin{proof}
We argue by contradiction and assume that there exists a finite cover $f:(Y,\Delta)\to (X,D)$ étale outside $D$ such that $T_Y(-\log \Delta)$ is not stable. The proof of Theorem~\ref{thm lc stable} shows that up to performing further covers, one can assume that $f$ is Galois and there exists a saturated subsheaf $\cF\subset \Omega_Y^{[1]}(\log \Delta)$ of rank $p\neq 0,\dim X$ such that $\det \cF \simeq \cO_Y$.

Decompose the Galois cover $f$ as $Y\overset{p}{\to} Z \overset{q}{\to} X$ according to Lemma~\ref{no ram} and set $G:=\mathrm{Gal}(p)$. Note that $G$ acts naturally on $\Omega_Y^{[1]}(\log \Delta)$. We claim that
\begin{equation}
\label{gal inv}
 \forall g\in G, \quad  g^*\cF=\cF.
 \end{equation}
 The desired contradiction would then follow. Indeed, $\cF$ would then induce a sheaf $\cF_Z\subset \Omega_Z^{[1]}(\log q^*D)$ with trivial determinant, which would contradict the strong stability of $T_X(-\log D)$ since $q$ is quasi-étale.  
 
To lighten notation, write $E^k=\Omega_Y^{[k]}(\log \Delta)$ for $k=1, \dots, n$. Denote by $\sigma \in H^0(Y, E^p)$ the $p$-form induced by $\cF$ (unique up to a scalar).  By Lemma~\ref{no ram}, we have $g^*\sigma=\sigma$ for any $g\in G$. In particular, $g^*\det \cF=\det \cF$. But $\det \cF\subset E^p$ determines $\cF\subset E^1$, as $\cF=\{e \in  E^1; e\wedge \sigma =0 \in E^{p+1}\}$. Therefore we get \eqref{gal inv}, as desired.
\end{proof}
\subsection{Application to rational connectedness}

Relying on the existence of the so-called MRC fibration (see \cite{Camp92, KMM92}), one can show that "stability implies rational connectedness". More precisely, one can prove the following result. 
\begin{prop}
\label{prop RC}
Let $(X, D)$ be a log canonical pair with $X$ compact Kähler and 
%$X$ has klt singularities, 
$D\neq 0$ reduced such that $K_X+D\sim_\Q 0$. If $T_X(-\log D)$ is stable, then $X$ is rationally connected. 
\end{prop}

\begin{rem}
We will see in the proof of Proposition~\ref{prop RC} that under the assumption of the proposition, $X$ automatically admits a projective modification. In particular, $X$ itself is projective provided it has rational singularities (see \cite{Nam02}). 
\end{rem}

As a consequence of Theorem~\ref{thm lc stable}, we get the following result. 

\begin{cor}
\label{cor RC}
Let $(X, D)$ be  log canonical pair with $D\neq 0$. If $(X, D)$ is either ICY or IHS, then $X$ is rationally connected. 
\end{cor}

\begin{rem}
Corollary~\ref{cor RC} strengthens item (2) in Proposition~\ref{proj}, because a complex projective variety $X$ which is rationally connected and has klt singularities is simply connected. Indeed, by \cite{Takayama2003}, it is enough to show that a resolution of singularities of $X$ is simply connected. But the latter is still rationally connected, and the claim follows from \cite[Corollary~4.18]{Deb}, see also \cite{Camp91}. 
\end{rem}

\begin{proof}[Proof of Proposition~\ref{prop RC}]
Let $\widetilde X\to X$ be resolution of $X$. A holomorphic $2$-form $\sigma \in H^0(\wX, \Omega_{\wX}^2)$ descends to a reflexive $2$-form $\tau$ on $X$ and the proof of Lemma~\ref{forms stable} below the form $\tau|_{X_{\rm reg}}$ is either zero or symplectic. If $\tau \neq 0$, the proof of Proposition~\ref{proj} shows that $\tau$ has poles along $D$, a contradiction. Therefore we have $H^0(\wt X, \Omega_{\wt X}^2)=0$ so that $\wt X$ is projective. 

 Next, let $p:X'\to X$ be a proper bimeromorphic model of $X$ such that $X'$ is smooth projective and its MRC fibration $f:X'\to Y$ (see \cite{Camp92, KMM92}) is a genuine fibration, i.e. a morphism with $f_*\cO_{X'}=\cO_Y$. Without loss of generality, one can assume that $Y$ is smooth. Moreover, $Y$ is not uniruled \cite{GHS} so that $K_Y$ is psef \cite{BDPP}. We have a diagram

%Consider the maximally rationally chain connected (MRCC) fibration $\pi:X\dashrightarrow Y$ of $X$ constructed by \cite{Camp92, KMM92}. It is an almost holomorphic fibration whose fibers are rationally chain connected. Since $X$ has klt singularities, \cite[Corollary~1.5]{HM07} shows that the fibers are actually rationally connected. Next, let $p:X'\to X$ be a birational model of $X$ for which the MRC fibration $f:X'\to Y$ becomes a genuine fibration, i.e. a morphism with $f_*\cO_{X'}=\cO_Y$. Without loss of generality, one can assume that $Y$ is smooth. Moreover, $Y$ is not uniruled \cite{GHS} so that $K_Y$ is psef \cite{BDPP}. We have a diagram

\[
\begin{tikzcd}
X \arrow[dr, dashed, "\pi", swap]  & \arrow[l,"p", swap] X' \arrow[d, "f"]\\
& Y
\end{tikzcd}
\]

The goal is to show that $Y=\{\rm pt\}$ is a point, from which the proposition will follow. First, we claim that 
\begin{equation}
\label{dim Y}
\dim Y <\dim X.
\end{equation}
Indeed, if it were not the case, then $f$ would be birational hence $K_X'$ would be psef. Write
\[K_{X'}+D'=p^*(K_X+D)+\sum_{i\in I} a_i E_i\]
where $E_i$ is $p$-exceptional and $D'$ is the strict transform of $D$. One can rewrite the previous equation as
\[K_{X'}+D'+\sum_{a_i<0} (-a_i) E_i= \sum_{a_i>0} a_i E_i.\]
Pick a closed positive $(1,1)$-current $T_{X'}\in c_1(K_{X'})$ and set
\[T:=T_{X'}+[D']+\sum_{a_i<0} (-a_i) [E_i].\]
By Lemma~\ref{descent} below, $T$ must coincide  with $\sum_{a_i>0} a_i [E_i]$, which is a contradiction with the fact that $D'\neq 0$ is not $p$-exceptional. Therefore \eqref{dim Y} holds. 

\medskip

Now, assume that $\dim Y>0$. The differential of $f$ yields a map $f^*\Omega_Y^1\to \Omega^1_{X'}$ which is clearly injective as a map of sheaves. Denote by $0\neq \cF'\subset \Omega^1_{X'}$ its image.  We claim that
\begin{equation}
\label{psef}
c_1(\cF')=f^*c_1(K_Y) \,\, \mbox{is} \,\, \mbox{psef}. 
\end{equation}
This is elementary. Indeed, let $\theta$ be a smooth closed $(1,1)$-form such that $\theta\in c_1(K_Y)$. Since $K_Y$ is psef, there exists $\varphi\in \mathrm{PSH}(Y,\theta)$ such that $T_Y:=\theta+dd^c \varphi$ is a positive current. Define $T':=f^*T_Y:=f^*\theta+dd^c(f^*\varphi)$, which is a well-defined current since $f$ is surjective. Clearly, $T'\in c_1(\cF')$. Moreover, $T'$ is positive. This last property can be checked locally on $Y$ and follows from the fact that the pullback of a psh function by a holomorphic map is psh. This shows \eqref{psef}. 

The sheaf $\cF'|_{ X'\setminus \mathrm{Exc}(p)}$ can be seen as a subsheaf of $\Omega_X^{[1]}|_{X\setminus p(\mathrm{Exc}(p))}$ and then one can extend it to a coherent subsheaf $\cF\subset \Omega_X^{[1]}$ on the whole $X$. We claim that 
\begin{equation}
\label{slope zero}
c_1(\cF) \cdot \alpha^{n-1}=c_1( \cF') \cdot p^*\alpha^{n-1}
\end{equation}
 for any Kähler class $\alpha$. Indeed, let $\pi:Z\to X$ be a modification such that $\cF_Z:=\pi^*\cF/{\rm tor}$ is locally free. Without loss of generality, one can assume that there is a factorization
 \[
\begin{tikzcd}
 & Z\arrow[dl, "\pi", swap] \arrow[d, "q"]\\
X & X' \arrow[l,"p"] 
\end{tikzcd}
\]
By definition, one has $c_1(\cF) \cdot \alpha^{n-1}=c_1(\cF_Z)\cdot \pi^*\alpha^{n-1}$. Away from $\mathrm{Exc}(\pi)$, both $\pi$ and $q$ are isomorphism onto their image, yielding isomorphisms of vector bundles $\cF_Z\simeq \pi^*\cF \simeq q^*\cF'$. In particular, $c_1(\cF_Z)-q^*c_1(\cF')$ is supported on $\mathrm{Exc}(\pi)$, hence 
\[c_1(\cF_Z)\cdot \pi^*\alpha^{n-1}=q^*c_1(\cF') \cdot q^*p^*\alpha^{n-1}=c_1(\cF') \cdot p^*\alpha^{n-1}\]
and \eqref{slope zero} follows. 

Now, recall that $\cF\subset \Omega_X^{[1]}$ is also a subsheaf of $ \Omega_X^{[1]}(\log D)$ and that there exists a closed positive current $T'\in c_1(\cF')$. Pick a Kähler metric $\omega \in \alpha$. By \eqref{slope zero}, we find
\[c_1(\cF) \cdot \alpha^{n-1}=\int_{X'} T' \wedge p^*\omega^{n-1}\ge 0,\]
which violates the stability of $\Omega_X^{[1]}(\log D)$. This ends the proof of the proposition.
\end{proof}

In the course of the proof of Proposition~\ref{prop RC}, we have used the following classical result. 

\begin{lem}
\label{descent}
Let $f:X\to Y$ be a surjective bimeromorphic morphism between normal compact complex varieties. Let $E$ be a (non-necessarily effective) $\R$-Cartier divisor on $X$ whose support is $f$-exceptional. Let $\theta$ be a smooth $(1,1)$-form on $Y$ with local potentials and let $T\in [f^*\theta]+c_1(E)$ be a closed positive $(1,1)$-current with local potentials. 

\noindent
Then there exists $S\in [\theta]$ a closed positive current with local potentials such that $T=f^*S+[E]$. 
\end{lem}

\begin{proof}
Pick a smooth $(1,1)$-form $\theta_E$ with local potentials representing $c_1(E)$. Then one can find a function $\varphi_E\in L^1(X)$ smooth outside $\mathrm{Supp}(E)$ and $u$ a quasi-psh function on $X$ (i.e. locally the sum of a smooth function and a psh function) such that 
\[[E]=\theta_E+dd^c \varphi_E,\quad  \mbox{and} \quad T=f^*\theta+\theta_E+dd^c u.\] 
Set $Z=f(\mathrm{Exc}(f))$ which is closed analytic of codimension at least two. On $X\setminus \mathrm{Exc}(f)\subset X\setminus \mathrm{Supp}(E)$, one can write $T=f^*\theta+dd^c(u-\varphi_E)$. Seeing $u-\varphi_E$ as a $\theta$-psh function on $Y\setminus Z$ via $f$, the extension theorem of Grauert-Remmert \cite{GR} allows us to find $v\in \mathrm{PSH}(Y,\theta)$ extending $u-\varphi_E$. Set $S:=\theta+dd^cv$. Since $u-\varphi_E=f^*v$ almost everywhere on $X$, we have
\[T-[E]=f^*\theta+dd^c(u-\varphi_E)=f^*\theta+dd^c f^*v=f^*S\]
as currents on $X$. The lemma follows.  
\end{proof}

\section{On pairs whose log tangent bundle is strongly stable}
\label{sec ss}

If $X$ is a manifold with $c_1(X)=0$ such that for any finite étale cover $f: Y\to X$, the tangent bundle $T_Y$ is stable with respect to some Kähler class $\alpha \in H^2(Y, \R)$, then $X$ is covered by either a ICY or an IHS manifold (the cover is needed in general, see e.g. \cite[Section 3, Exemple (3)]{Bea83}). One can ask whether the same holds for log Calabi-Yau pairs $(X, D)$:

\begin{question}
\label{quest}
Let $(X,D)$ be as in the Main Setup. Assume that  $T_X(-\log D)$ is strongly stable. Is it true that $(X,D)$ is either ICY or IHS?
\end{question}

The goal of this section is to provide some evidence towards a positive answer to the question above, cf Theorem~\ref{thm dim 9} below. 

\begin{rem}
It follows from Corollary~\ref{cor RC} that if $X$ is smooth and $T_X(-\log D)$ is stable with $D\neq 0$, then $X$ is simply connected. In particular, strong stability is the same as stability and being ICY (resp. IHS) is the same as being CY (resp. HS). Yet we chose to state the above question using the "stronger" notions since the question also makes sense for singular pairs, where the "strong" and "weak" notions need not coincide. For singular pairs though, the expectation would be that $(X,D)$ admits a finite quasi-étale cover which is ICY or IHS (think of the quotient of an IHS pair by an antisymplectic involution).
\end{rem}

\begin{rem}
The fact the property of being an ICY/IHS pair (resp. a pair with strongly stable logarithmic tangent bundle) is preserved under finite covers étale away from the boundary, i.e. Proposition~\ref{icy ihs stable} and Proposition~\ref{sstable inv finite}, provides another hint of evidence to support a positive answer for Question~\ref{quest}. 
\end{rem}
%\begin{set}
%\label{set 2} Let $(X, D)$ and $\alpha$ be as in the Main Setup. We assume additionally that $X$ is projective, $D\neq 0$ and that for any finite cover $f:Y\to X$ étale away from $D$, the sheaf $T_Y(-\log \Delta)$ is $f^*\alpha$-stable, where $\Delta:=f^{-1}(D)$.
%\end{set}

{\it A quick refresher on holonomy groups.} Let $F$ be a vector bundle on $X$ with $c_1(F)=0$ and fix a Kähler metric $\omega\in \alpha$. Assuming that $F$ is $\alpha$-polystable, then by \cite{Don87,UY2} it admits a hermitian metric $h$ such that $\Theta(F,h)\wedge \omega^{n-1}=0$. In particular, any holomorphic section $\sigma\in H^0(X,F)$ is parallel, i.e. $D\sigma=0$ where $D$ is the Chern connection associated to $h$ (indeed, one has $\Delta_\omega |\sigma|^2=|D\sigma|^2$ and the result follows by integrating by parts). In particular, the smooth isomorphism $\sharp:F\to F^*$ induces an isomorphism
\begin{equation}
\label{iso dual}
H^0(X,F)\simeq H^0(X,F^*)
\end{equation}
%It follows immediately that \eqref{iso dual} holds if $F$ is merely $\alpha$-polystable.

\smallskip
Fix $x\in X$ and consider the holonomy group $G:=\mathrm{Hol}(E,h,x)\subset U(F_x,h_x)\simeq U(n,\C)$. Its connected component $G^\circ$, equipped with a surjection $\pi_1(X,x)\to G/G^\circ$. The holonomy principle explained above (i.e. global holomorphic sections are parallel) implies that 
%for any integers $p,q\ge 0$, 
the evaluation map $\mathrm{ev}_x$ yields a isomorphism
\begin{equation}
\label{bochner}
H^0(X,F)\longrightarrow F_x^G
\end{equation}
%\[H^0(X,F^{\otimes p}\otimes (F^*)^{\otimes q}) \longrightarrow (F^{\otimes p}\otimes (F_x^*)^{\otimes q})^G \]
between global sections of $F$ and $G$-invariants vectors at $x$. Similarly, if $F'\subset F$ is a subbundle of zero slope of rank $r$, it induces a holomorphic section of the polystable bundle $\Lambda^rF \otimes (\det F)^{-1}$ and one sees easily that $F'$ has to be parallel (i.e. preserved by $D$) hence $F_x'$ is $G$-invariant. In particular, $F$ is stable if and only if the $G$-representation $F_x$ is irreducible. Let us also recall that the holonomy of tensor powers $F^{\otimes p}\otimes (F^*)^{\otimes q}$ is still $G$, acting on $F_x^{\otimes p}\otimes (F_x^*)^{\otimes q}$ via the natural action induced by the action of $G$ on $F_x$.

Finally, if $\pi_1(X,x)=\{1\}$, then $\det F \sim \cO_X$ and $G$ is a {\it connected} subgroup of $SU(F_x,h_x)$. In particular, the complexification $G^\C\subset SL(F_x)$ is a reductive group. Moreover, if $F$ is stable, then $G^\C$ is semisimple. Indeed, in that case the center of $G^\C$ is finite (since elements in the center produce $G^\C$-equivariant endomorphisms of $F_x$, hence must be of the form $\lambda \mathrm{Id}_{F_x}$ with $\lambda^n=1$), hence trivial by connecteness of $G^\C$. \\

The following elementary result allows to settle Question~\ref{quest} positively when $\dim X\le 5$, compare \cite[\textsection~8.B]{GKP} for arguments in a similar vein.

\begin{lem}
\label{forms stable}
Let $(X,D)$ be as in the Main Setup. Assume that $T_X(-\log D)$ is stable. Then either $H^0(X, \Omega_X^2(\log D))$ vanishes or it is spanned by a symplectic logarithmic $2$-form. In particular, $X$ is projective and Question~\ref{quest} has a positive answer if $\dim X \in \{2, 3, 4,5\}$. 
\end{lem}

\begin{proof}
Set $E:=T_X(-\log D)$ and fix $\Omega\in H^0(X, K_X+D)$ a non-zero element. Since any tensor power of $E$ is polystable, the isomorphism \eqref{iso dual} yields 
\begin{equation}
\label{iso dual 2}
H^0(X,E^{\otimes p} \otimes (E^*)^{\otimes q})\simeq H^0(X,E^{\otimes q} \otimes (E^*)^{\otimes p})
\end{equation}
for any non-negative integers $p,q$. 

Next, assume that there exists a non-zero element $\sigma\in H^0(X, \Lambda^2E^*)$. The contraction of $\sigma$ induces a non-zero map $E\to E^*$, and the latter has to be an isomorphism since $E$ is stable of slope zero. Therefore $n$ is even and $\sigma$ is symplectic. Let $\tau$ be another logarithmic $2$-form; $\tau$ is automatically symplectic by the previous argument. For $\lambda \in \C$, one has 
\[(\lambda \sigma+\tau)^n = P(\lambda) \Omega,\]
 where $P$ is a polynomial of degree $n$ such that $P(0)\neq 0$. In particular, $P$ has a root $\lambda_0 \in \C^*$. It forces $\lambda_0\sigma+\tau$ to be degenerate, hence zero. Therefore $\tau\in \C \sigma$, as claimed.
 
 The projectivity of $X$ follows from the above paragraph just as in the proof of the first item in Proposition~\ref{proj}.
 
 It remains to show the last assertion. We first note that for $p\in \{1, \ldots, n\}$, the contraction of a trivialization of $-(K_X+D)=\det E$ induces an isomorphism 
 \begin{equation}
 \label{duality}
 \Lambda^{n-p}E^*\simeq \Lambda^p E.
 \end{equation}
Using \eqref{duality} for $p=1$, we get 
\begin{equation}
\label{duality 2}
H^0(X, \Lambda^{n-1}E^*)=0.
\end{equation} 
Moreover, combining \eqref{duality} with \eqref{iso dual 2}, we have
 \begin{equation}
 \label{iso dual 3}
H^0(X, \Lambda^{n-p}E^*)\simeq H^0(X, \Lambda^p E^*).
 \end{equation}

We now assume that $(X,D)$ has strongly stable log tangent bundle and answer Question~\ref{quest}. We deal with each dimension separately, starting from $n=3$ since in the case $n=2$ the pair $(X,D)$ is automatically IHS.
  \smallskip
  
 $\bullet \, n=3$. We have $H^0(X, \Lambda^2E^*)=0$ by the first part, and the same holds for any finite étale cover, hence $(X,D)$ is ICY.
 %(the possible presence of orbifold singularities on $Y$ does not affect the argument). 
   \smallskip
   
 $\bullet \, n=4$. Given a finite étale cover $f:(Y,\Delta)\to (X,D)$, the pair $(Y,\Delta)$ carries no non-zero logarithmic $p$-forms for $p=1,3$ thanks to \eqref{duality 2}. If there is such a pair $(Y,\Delta)$ carrying a non-zero logarithmic $2$-form then $(Y,\Delta)$ is IHS by the first part. The argument in Proposition~\ref{proj} shows that $h^0(Y, \Omega_Y^k)=0$ for any $k>0$. This holds for $X$ as well. Therefore,   $\chi(Y, \cO_Y)=\chi(X,\cO_X)=1$, hence $\deg(f)=1$ and $f$ is an isomorphism so that $\widehat{\pi}_1(X)=1$. Therefore $(X,D)$ is either ICY or IHS. 
    \smallskip
   
 $\bullet \, n=5$. We claim that $(X,D)$ is ICY. Since $n$ is odd,  the first part and \eqref{duality 2} yield $H^0(X, \Lambda^p E^*)=0$ for $p=1, 2, 4$. Thanks to \eqref{iso dual 3}, this implies that the previous vanishing also holds for $p=3$. This applies to any finite étale cover, showing the claim (actually one has $\widehat{\pi}_1(X)=1$ thanks to the same argument as in the case $n=4$). 
 \end{proof}

 %it is enough to show that there are no non-zero logarithmic $3$-form (and that the same holds for any finite log étale cover). By \eqref{iso dual 2}, a non-zero $3$-form would induce a non-zero section of $\Lambda^2E\simeq \Lambda^2(E^*)^*$, which in turns induces a non-zero map $E^*\to E^{**}\simeq E$. Stability implies that the latter map is an isomorphism, hence we would get a logarithmic symplectic $2$-form, which contradicts the fact that $n$ is odd.    

%
%\begin{rem}
%It would be interesting to prove Corollary~\ref{cor ICY IHS RC} without appealing to the stability result given by Theorem~\ref{thm lc stable}. It is not completely clear in the above argument how to rule out a diagram like \eqref{RC}; of course such a diagram is expected to produce a reflexive form of intermediate degree on $X$ but this is not so obvious since $K_{Y_k}$ may not be Cartier (i.e. the trivial line bundle). And  if $Y_k'\to Y_k$ is the index one cover so that $K_{Y_k}'\sim \cO_{Y_k'}$, then the resulting cover $\wh X \times_{Y_k} Y_k' \to \wh X$  need not étale away from $\overline D$. 
%\end{rem}

In order to go further, we will rely on the following result which rules out the existence of logarithmic holomorphic Riemannian metrics. Its proof uses crucially the simple connectedness of $X$, i.e. Proposition~\ref{prop RC}. 

\begin{lem}
\label{lem no RM}
Let $(X, D)$ be as in the Main Setup. Assume that $T_X(-\log D)$ is stable. Then
\[H^0(X, S^2\Omega_X^1(\log D))=0.\]
\end{lem}

\begin{proof}
Set $E:=T_X(-\log D)$. A non-zero element in $\sigma\in H^0(X, S^2E^*)$ induces a non-zero map $f:E\to E^*$. Since $E$ is stable with vanishing slope, $f$ has to be an isomorphism. In other words, $\sigma$ induces a holomorphic Riemannian metric on $E$. 

Since $E\subset T_X$ is preserved under the Lie bracket, the  Levi-Civita connection induced by $\sigma$ on $E$ is a holomorphic connection (see e.g. \cite[Lemma~7.3]{Dru16}). This implies that $c_i(E)=0 \in H^{2i}(X, \C)$ for all $i=1, \dots, n$ by \cite[Theorem~4]{Atiyah}. Since $E$ is stable, it follows that $E$ is unitary flat, i.e. given by a representation $\pi_1(X)\to \mathrm{GL}(n,\C)$. To see this, fix $\omega\in \alpha$ a Kähler metric, consider $h$ a Hermite-Einstein metric on $E$ (i.e. $\Theta(E, h)\wedge \omega^{n-1}=0$) and apply \cite[Lemma~4.4.12]{Koba}. By Proposition~\ref{prop RC}, $E$ must be trivial, a contradiction.
\end{proof}

The following theorem is the main result of this section. Its proof makes use of the holonomy principle and the classification of algebraic groups, a strategy which already appeared in \cite{BK08} and \cite{Dru16}. 
\begin{thm}
\label{thm dim 9}
Question~\ref{quest} has a positive answer if $\dim X\le 9$.
\end{thm}

\begin{proof}
We look at the complexified holonomy group $H:=G^\C$ of $(E,h)$. By Proposition~\ref{prop RC}, $H$ is a connected semisimple group acting irreducibly on the vector space $V:=F_x$. If $H=SL_n$ or $H=Sp_n$, we are done. The case $H\subset SO_n$ can be excluded thanks to Lemma~\ref{lem no RM}. From now on, we assume that $H$ is not in one of these three cases. For $k\in \{0,\ldots, 6\}$, we set $d_k:=\dim (\Lambda^k V)^H=\dim H^0(X,\Lambda^k E^*)$ thanks to \eqref{bochner} as well as $e_2:=\dim (S^2V^*)^H=\dim H^0(X,S^2 E^*)$. We deal with each dimension separately by going through the classification of such representations.  Since we are only interested in the numbers $d_k$ (or $e_2$), it is enough to list representations that are not dual of each other (thanks to \eqref{iso dual}, or the fact that a unitary, hence semisimple, representation contains the trivial representation if and only if its dual does). The tables have been obtained with the help of SageMath and all relevant code is reproduced in Appendix~\ref{appendix code}. \\

$\bullet \, n=6$. All we need to compute is $d_3$ (and $d_2$ too, if one wants to determine the type of the pair). By Lemma~\ref{forms stable}, the proposition will follow if one can prove that $d_3=0$. To prove it, we use the classification of the pairs $(H,V)$ as above; there are fours cases left to consider. They are summarized in Table~\ref{dim 6} below.  
\begin{table}[htbp]
  \centering
  \caption{The dimension $6$ case}
  \begin{tabular}{|c|c|c|c|}
    \hline
     \label{dim 6}
    $H$ & $V$ & $d_2$ & $d_3$ \\
    \hline 
    $SL_2$ & $S^5\mathbb{C}^2$ & 0 & 0 \\
    \hline
    $SL_3$ & $S^2\mathbb{C}^3$ & 0 & 0 \\
    \hline
    $SL_2 \times SL_3$ & $\mathbb{C}^2 \otimes \mathbb{C}^3$ & 0 & 0 \\
    \hline
    $SL_2 \times SO_3$ & $\mathbb{C}^2 \otimes \mathfrak{so}_3$ & 1 & 0 \\
    \hline
  \end{tabular}
\end{table}

 \bigskip
 In each of the fours cases, the numbers $(d_k)$ are those of an ICY or IHS pair. \\
 %Since the argument is insensitive to possible orbifold singularities, it shows the case $n=6$ of the proposition.\\

$\bullet \, n=7$. Thanks do duality, we again only need to compute $d_3$ here (recall that $d_2=0$ because $n$ is even). Because $7$ is prime, we only need to look at simple Lie algebras. As the cases of the standard representations of $SL_7$ and $SO_7$ respectively have been treated already, we are left with $G_2\subset SO_7$ (which is then also excluded) and $SL_2$ with the representation $S^6\C^2$. It turns out that $d_3=1$, but $e_2=1$ as well, hence it is excluded. Hence we are done with the case $n=7$.\\

$\bullet \, n=8$. Here we need to compute $d_3,d_4$ (and $d_2$, for type) and we will also need to compute $e_2$ to rule out some cases. The case of $SL_3$ acting on $\mathfrak{so}_3$ by the adjoint action can be excluded since the action is orthogonal as it preserves the Killing form. The remaining cases are treated in the Table~\ref{dim 8} below, where the last two cases are ruled out since $e_2\neq 0$.

\begin{table}[htbp]
  \centering

  \caption{The dimension $8$ case}
  \begin{tabular}{|c|c|c|c|c|c|}
    \hline
     \label{dim 8}
    $H$ & $V$ & $d_2$ & $d_3$ & $d_4$ & $e_2$ \\
    \hline 
    $SL_2$ & $S^7\mathbb{C}^2$ & 1 & 0 & 1 & 0 \\
    \hline
    $SL_2 \times SL_4$ & $\mathbb{C}^2 \otimes \mathbb{C}^4$ & 0 & 0 &0 &0 \\
    \hline
    $SL_2 \times SL_2$ & $\mathbb{C}^2 \otimes S^2\C^3$ & 0 & 0 &1&1 \\
    \hline
    $SL_2 \times Sp_4$ & $\mathbb{C}^2 \otimes\C^4$ & 0 & 0 &1&1 \\
    \hline
  \end{tabular}
\end{table}

$\bullet \, n=9$. Here we need to compute $d_3,d_4$ ($d_2=0$ since $n$ is odd) and $e_2$ for the same reason as in the $n=8$ case. The product case $SO_3\times SO_3$ acting via the adjoint representation on $\mathfrak{so}_3\oplus \mathfrak{so}_3$ is orthogonal hence can be ruled out. The remaining cases are listed in the Table~\ref{dim 9} below, and the first case is excluded because $e_2\neq0$. 
\begin{table}[htbp]
  \centering
  \caption{The dimension $9$ case}
  \begin{tabular}{|c|c|c|c|c|}
    \hline
     \label{dim 9}
    $H$ & $V$ &  $d_3$ & $d_4$ & $e_2$ \\
    \hline 
    $SL_2$ & $S^8\mathbb{C}^2$ & 0 & 1 & 1 \\
    \hline
    $SL_3 \times SL_3$ & $\mathbb{C}^3 \otimes \mathbb{C}^3$  & 0 &0 &0 \\
    \hline
    $SL_3 \times SO_3$ & $\mathbb{C}^3 \otimes \mathfrak{so}_3$ & 0 &0&0 \\
    \hline
  \end{tabular}
\end{table}
This ends the proof of the proposition.
\end{proof}

\begin{rem}
\label{no dim 10}
Unfortunately, the above approach collapses when $\dim X=10$. Indeed, once we set aside $SL_{10}, Sp_{10}, SO_{10}$ and $SO_5$ (acting orthogonally on $\mathfrak{so}_5$), we get the following table
\begin{table}[htbp]
  \centering
  \caption{The dimension $10$ case}
  \begin{tabular}{|c|c|c|c|c|c|c|}
    \hline
     \label{dim 10}
    $H$ & $V$ &  $d_2$ & $d_3$ & $d_4$ & $d_5$ & $e_2$ \\
    \hline 
    $SL_2$ & $S^9\mathbb{C}^2$ & 1 & 0 & 2 & 0 & 0 \\
    \hline
      $SL_3$ & $S^3\mathbb{C}^3$ & 0 & 1 & 0 & 0 & 0 \\
    \hline
      $SL_4$ & $S^2\mathbb{C}^4$ & 0 & 0 & 0 & 0 & 0 \\
    \hline
      $SL_5$ & $\Lambda^2\mathbb{C}^5$ & 0 & 0 & 0 & 0 & 0 \\
    \hline
    $SL_2 \times SL_5$ & $\mathbb{C}^2 \otimes \mathbb{C}^5$  & 0 & 0 & 0 & 0 & 0 \\
    \hline
        $SL_2 \times SO_5$ & $\mathbb{C}^2 \otimes \mathbb{C}^5$  & 1 & 0 & 1 & 0 & 0 \\
    \hline
    $SL_2 \times SL_2$ & $\mathbb{C}^2 \otimes S^4\C^2$ & 1&0 &2&0&0 \\
    \hline
  \end{tabular}
\end{table}
where the first two rows and the last row are not of ICY or IHS type. The downside of the argument above is that it does not rely on the fact that $E$ is the log tangent bundle and applies to any stable bundle. If $X\setminus D$ were to carry a complete Ricci-flat Kähler metric for which the Bochner principle would hold (between parallel tensors on $X\setminus D$ and global sections of tensor powers of $E$), then the additional constraints shared by {\it Riemannian} holonomy groups would force $G$ (resp. $H$) to be $SU_n$ or $Sp_n\cap U_n$ (resp. $SL_n$ or $Sp_n$). Unfortunately, the only examples of $(X,D)$ where those conditions are known to be met are when $X$ is Fano and $D$ is smooth (see \cite[Theorem~A]{CG25}) but then $(X,D)$ is ICY for elementary reasons (see e.g. \cite[Proposition~2.5]{CG25}).
\end{rem}

%\begin{lem}
%\label{stable}
%In the Main Setup, assume additionally that 
%\begin{enumerate}
%\item For any integer $p=1, \ldots, n-1$, we have $H^0(X, \Omega_X^p(\log D))=0.$
%\item $H_1(X,\Z)=0$.
%\end{enumerate}
%Then $\Omega_X^1(\log D)$ is stable with respect to $\alpha$. 
%\end{lem}
%
%\begin{rem}
%Given condition 1 with $p=1$, we have automatically $H^1(X,\Z)=0$ hence condition 2 is equivalent to $H_1(X,\Z)$ being torsion free. 
%\end{rem}

%Similarly, one has the following statement. 
%
%\begin{lem}
%\label{stable}
%In the Main Setup, assume additionally that $n=2m$ is even and 
%\begin{enumerate}
%\item The exists a holomorphic symplectic form $\sigma\in H^0(X,\Omega_X^2(\log D))$.
%\item We have $\bigoplus_{p=0}^n H^0(X,\Omega_X^p(\log D))=\C[\sigma]$.
%\item $H_1(X,\Z)=0$.
%\end{enumerate}
%Then $\Omega_X^1(\log D)$ is stable with respect to $\alpha$. 
%\end{lem}
%
%\begin{proof}
%Arguing as in the proof of Lemma~\ref{stable}, a destabilizing subsheaf $\cF \subset \Omega_X^1(\log D)$ of rank $r\neq 0,n$ must have trivial determinant and therefore induces a non-zero element $\omega\in H^0(X,\Omega^r(\log D))$.  By our assumptions, we must have $r=2k$ even and $\omega=\lambda \sigma^k$ for some $\lambda \neq 0$. For $x$ general, one can find coordinates $(z_i)$ such that $\cF_x=\langle dz_1, \ldots, dz_r\rangle$ so that up to a constant, we have $\omega_x = dz_1\wedge\ldots \wedge dz_r$. Now, since $\sigma$ is symplectic, any vector $v\in T_{X,x}$ such that $i_v\sigma^k=0$ satisfies $v=0$. We apply this to $v=\frac{\partial}{\partial z_{r+1}}$ to get the desired contradiction.
%\end{proof}

\section{A simply connected but non-polystable pair}
\label{ex non PS}

In \cite{CG25}, it was showed that the logarithmic tangent bundle of the pair $(\mathbb P^n, D_1+D_2)$ where $D_i$ are general hypersurface of degree $\frac{n+1}{2}$ ($n\ge 3$ odd) is not polystable. This has to do with the quasi-Albanese map $\mathbb P^n\setminus D \to \mathrm{Alb}(\mathbb P^n, D)\simeq \C^*$ which provides a trivial quotient of $T_{\P^n}(-\log D)$ which cannot split. Therefore one can ask whether for a given pair $(X,D)$ with $K_X+D\sim \cO_X$, the obstruction for $T_X(-\log D)$ to be polystable comes only from the space $H^0(X, \Omega^1_X(\log D))$, or more generally from $\pi_1(X\setminus D)$ (recall that there is a non-canonical splitting $H^1(X\setminus D, \C)\simeq  H^0(X, \Omega^1_X(\log D))\oplus H^1(X, \cO_X)$). The goal of this section is to show that this is not the case, even when $D$ is ample.\\

Let $m\ge 1$ be an integer. We set $X:=\P^1\times \P^m$ and pick $\Delta\in |\cO_X(2,m+1)|$ a general element. In particular, we have $K_X+\Delta=0$. Next, let $a,b$ be integers to be determined later and set $L=\cO_X(a,b)$. We define 
\[Y:=\P(L\oplus \cO_X), \quad \pi:Y\to X.\]
The manifold $Y$ has dimension $n:=m+2$. 
The $\P^1$ bundle $Y\to X$ admits two distinguished sections $D_0$ and $D_\infty$ given respectively by $\P(0\oplus \cO_X)$ and $\P(L\oplus 0)$. The map $[\ell,z]\mapsto \frac \ell z$ induces a meromorphic section of $\pi^*L$ whose divisor is precisely $D_0-D_\infty$. In particular, we get 
\begin{equation}
\label{mero}
\pi^*L\simeq \cO_Y(D_0-D_\infty).
\end{equation}
If $\Omega$ (resp. $\frac{dz}{z}$) is a trivialization of $K_X+\Delta$ (resp. $K_{\P^1}+\{0\}+\{\infty\}$) then the local expression $\pi^*\Omega\wedge \frac{dz}{z}$ induces a well-defined meromorphic $(m+2)$-form on $Y$ with log poles along the SNC divisor $D:=\pi^*\Delta+D_0+D_\infty$. In particular, we get
\begin{equation}
\label{log CY}
K_Y+D=0.
\end{equation}
The following result is a simplified version of what we will prove in this section. 
\begin{thm}
\label{thm ex}
For any integer $n\ge 3$, there exists a log smooth pair $(Z,B)$ with $\dim Z=n$ and $K_Z+B\sim \cO_Z$ such that
%Assume that $m$ is even and take $(a,b)=(1, \frac m2)$. Then the pair $(Y, D)$ considered above enjoys the following properties. 
\begin{enumerate}[(i)]
\item $Z$ is a Fano manifold.
\item $\pi_1(Z\setminus B)=\{1\}$. 
\item $h^0(Z, \Omega_Z^p(\log B))=1$ if $p\in \{0,n-1, n\}$ and zero otherwise. 
\item $T_Z(-\log B)$ is not polystable.  
\end{enumerate}
\end{thm}

\begin{rem}
When $X$ is compact Kähler of dimension $n$ with $K_X\sim \cO_X$, then one can see from Hodge theory that the pairing 
\[
\begin{array}{ccc}
H^0(X, \Omega_X^p) \times H^0(X, \Omega_X^{n-p}) & \longrightarrow& \C\\
(\alpha,\beta)&\mapsto& \int_X \alpha \wedge \beta \wedge \overline \Omega
\end{array}
\]
is non-degenerate for any $p=0,\dots, n$, where $\Omega\in H^0(X,K_X)$ is a trivialization. In particular, there is an isomorphism $H^0(X, \Omega_X^p) \simeq H^0(X, \Omega_X^{n-p})^*$. Item (3) in Theorem~\ref{thm ex} shows that this fails to be hold in the pair setting. 
\end{rem}

\begin{rem}
\label{optimal}
Theorem~\ref{thm ex} is sharp in the sense that if a $2$-dimensional pair $(X,D)$ satisfies that $\pi_1(X\setminus D)=\{1\}$, then $T_X(-\log D)$ is automatically stable. Indeed, a non-trivial saturated destabilizing sheaf $L\subset \Omega_X^1(\log D)$ is necessarily isomorphic to $\cO_X$ since $\pi_1(X)=\{1\}$, cf Lemma~\ref{ind pol}. Therefore $L$ induces a non-zero  logarithmic $1$-form, contradicting the assumption $\pi_1(X\setminus D)=\{1\}$. 
\end{rem}

\subsection{Logarithmic forms on $(Y,D)$}
\begin{lem}
\label{no one form}
We have 
\[H^0(Y,\Omega_Y^1(\log D))\simeq
\begin{cases}
 \C & \mbox{if} \, c_1(L)\in \R c_1(\Delta) \\
 0 & \mbox{otherwise.}
 \end{cases}
 \]
\end{lem}

\begin{proof}
We start with the elementary vanishing
\begin{equation}
\label{no form}
H^0(Y,\Omega_Y^1)=0.
\end{equation}
This is an immediate consequence of the simple connectedness of $Y$, and the latter follows e.g. from the long exact sequence in homotopy for the $\P^1$-bundle $Y\to X$ which reads $1=\pi_1(\P^1)\to\pi_1(Y)\to \pi_1(X)=1$. 

\smallskip
Given a logarithmic one-form $\omega\in H^0(Y,\Omega_Y^1(\log D))$ the residue theorem ensures that 
\begin{equation}
\label{res}
a_\Delta \pi^*\Delta+a_0 D_0 +a_\infty D_\infty = 0 \in H^2(Y, \R),
\end{equation}
where the $a_\bullet$ are the residues of $\omega$ along the respective divisors. Restricting the above identity to $D_0$ and $D_\infty$ respectively, plugging in \eqref{mero} and using that $\pi$ induces an isomorphism $D_i\to X$, we get in $H^2(X,\R)$ the following equations
\begin{equation}
\label{res2}
a_\Delta \Delta+a_0 L =0, \quad a_\Delta \Delta-a_\infty L=0.
\end{equation}

\smallskip
If $c_1(L)\not \in \R c_1(\Delta)$, then $a_\Delta=a_0=a_\infty=0$ and $\omega \in H^0(Y,\Omega_Y^1)$ but the latter space vanishes by \eqref{no form}. 

\smallskip
We can now assume that $c_1(L)=\lambda c_1(\Delta)$ for some $\lambda \in \mathbb Q$. We distinguish two cases. 

$\bullet$ If $\lambda=0$, then \eqref{res2} forces $a_\Delta=0$. Next, we have $D_0=D_\infty$ in $H^2(Y,\R)$ by \eqref{mero}, hence \eqref{res} implies $a_0=-a_\infty$. Therefore, the cokernel of $H^0(Y,\Omega_Y^1)\to H^0(Y,\Omega_Y^1(\log D))$ has dimension at most one, hence $H^0(Y,\Omega_Y^1(\log D))$ has dimension at most one by \eqref{no form}. Since $L$ is numerically trivial, it is trivial (as $X$ is simply connected). Therefore, we have an isomorphism $Y\simeq \P^1\times X$. Now the $1$-form $\frac {dz}{z}$ on $\C^*\subset \P^1$ induces a non-zero logarithmic one-form on $Y$ with poles along $D_0+D_\infty$. 

\smallskip
$\bullet$ If $\lambda \neq 0$, then \eqref{res2} yields $a_0=-a_\infty$ and $a_\Delta=-\lambda a_0$. By a similar argument as above, this implies that $H^0(Y,\Omega_Y^1(\log D))$ has dimension at most one. It remains to exhibit a non-zero logarithmic one-form. Let us assume for now that $\lambda \in \Z$. We denote by $s_\Delta$ a section of $\cO_X(\Delta)$ such that $\mathrm{div}(s_\Delta)=\Delta$ and we set $s_L:=s_\Delta^{\otimes \lambda}$. Since $s_L$ does not vanish on $X\setminus \Delta$ is trivial, we get an isomorphism $\pi^{-1}(X\setminus \Delta) \simeq \P^1\times (X\setminus \Delta)$ given by $[\ell,t]\mapsto [\frac{\ell}{s_L},t]$. We claim that the logarithmic one-form $\frac{dz}{z}$ on $\P^1$ extends via the above isomorphism to a logarithmic one-form $\omega$ on $Y$ with poles along $D$. This is a local argument near $\pi^{-1}(\Delta)$. We fix a point $x\in \Delta$ and a neighborhood $U\subset X$ such that  $L|_U$ has a trivializing section $e$. For $\ell \in L|_U$, write $\ell=we$. Also, one can write $s_L=fe$ for some holomorphic function $f$ vanishing along $\Delta$ at order $\lambda$. Under the above trivialization and away from $D_0+D_\infty$, $\omega$ becomes $\pi^*\frac{d(w/f)}{w/f}$ which is indeed logarithmic along $\pi^*\Delta$.

It remains to treat the case when $\lambda \notin \Z$. Given the type of $\Delta$, the only possibility is that $L$ is a square root of $\pm \Delta$. Assume e.g. that $\lambda = \frac 12$.  Consider the associated degree two cyclic cover $p:X'\to X$  branched along $\Delta$, i.e. $X'=\{\ell \in L, \ell^2=s_\Delta\}$. We set $Y':=X'\times_X Y=\mathbb P(p^*L\oplus \cO_{X'})$, $\Delta'=p^{-1}(\Delta)$ and $\pi':Y'\to X'$. The section $e$ of $p^*L=L\times_X X'$ given by $e(\ell)=(\ell,\ell)$ is non-vanishing on $X'\setminus \Delta'$ hence yields an isomorphism  $\pi'^{-1}(X'\setminus \Delta')\simeq\P^1\times (X'\setminus \Delta')$. As in the previous case one can construct a logarithmic one-form $\omega'$ on $Y'$ with poles along the inverse image $D'$ of $D$ under $Y'\to Y$. The generator of the Galois group $\Z/2\Z$ of the cover $Y'\to Y$ sends $[e,t]$ to $[-e,t]$ hence it is straightforward to see that it preserves $\omega'$. Therefore, the latter descends to $Y$ as desired. 
\end{proof}

\begin{rem}[An alternative proof]
One can also argue as follows in the case $c_1(L)\in \R c_1(\Delta)$. The map $\pi$ induces a $\C^*$-bundle $Y\setminus D\to X\setminus \Delta$. To be more precise, set $L_0:=L|_{X\setminus \Delta}$ which is trivial in $H^2(X\setminus \Delta, \R)$ by assumption. As $\pi$ is isomorphic to $L_{0}^\times \to X\setminus \Delta$, the Gysin exact sequence yields
\[0\to H^1(Y,\R)\to H^1(Y\setminus D,\R) \overset{\pi_*}{\to} H^0(X\setminus \Delta,\R)\to H^2(Y\setminus D, \R)\]
where the last map is the cup product with $\pi^*c_1(L_0)=0$.  This yield $H^1(Y\setminus D,\R) \simeq \R$. Now a result of Deligne gives a non-canonical isomorphism \[H^1(Y\setminus D, \C)=H^0(Y,\Omega^1(\log D))\oplus H^1(Y,\cO_Y)\] and the result follows from the vanishing $H^1(Y,\cO_Y)$, cf \eqref{no form}.

Note that one can also treat the case $c_1(L)\not\in \R c_1(\Delta)$ along similar lines, but this requires to know that $c_1(L|_{X\setminus \Delta})\neq 0 \in H^2(X\setminus \Delta, \R)$. The latter (elementary) fact is established in Step 2 of the proof of Proposition~\ref{SC}.
% under the assumption $m\ge 2$. 
\end{rem}

\begin{rem}
\label{rem ind}
In the course of the proof (see \eqref{res2} and the line below it), we have seen that if $c_1(L)\not \in \R c_1(\Delta)$, then $D_0,D_\infty$ and $\pi^*\Delta$ are independent in $H^2(Y,\R)$. 
\end{rem}

\begin{lem}
\label{p forms}
Assume that $c_1(L)\notin \R c_1(\Delta)$ and $c_1(L)\cdot c_1(\Delta) \neq 0 \in H^4(X,\R)$. Then for any integer $p$ with $2\le p \le n$, we have 
\[H^0(Y,\Omega_Y^p(\log D))\simeq
\begin{cases}
 \C & \mbox{if} \, p\in \{n-1,n\} \\
 0 & \mbox{otherwise.}
 \end{cases}
 \]
Moreover, the space of logarithmic $(n-1)$-forms on $(Y,D)$ is generated by the pullback of a trivialization of $K_X+\Delta$ by $\pi$.  
\end{lem}

\begin{rem}
The second condition on $L,\Delta$ is equivalent to the following: either $m=1$ and $a(m+1)+ 2b \neq 0$ or $m\ge 2$ and either $a(m+1)+ 2b \neq 0$ or $b\neq 0$. 
\end{rem}

\begin{proof}
For $p=n$, this follows from \eqref{log CY}. We assume $p\le n-1$ from now on. Set $\tilde \Delta:= \pi^{-1}(\Delta)$ and consider the residue exact sequence
\[0\to \Omega_Y^p \to \Omega_Y^p(\log D)\to \Omega_{\tilde \Delta}^{p-1}(\log({D_0}|_{\tilde \Delta}+ {D_\infty}|_{\tilde \Delta}))\oplus \bigoplus_{i=0,\infty} \Omega^{p-1}_{D_i}(\log( \tilde \Delta|_{D_i})\]
Since $Y$, is Fano, we have $H^0(Y, \Omega_Y^p)=0$. Next, since $\pi$ induces an isomorphism $D_i\to X$ mapping $D_i\cap \tilde \Delta$ to $\Delta$, the vector space $H^0(D_i, \Omega^{p-1}_{D_i}(\log( \tilde \Delta|_{D_i}))$ is isomorphic to $H^0(X, \Omega^{p-1}_{X}(\log \Delta))$ which is zero by e.g. Lemma~\ref{no p form}, as $p\le \dim X$. All in all, we find
\begin{equation}
\label{ineq 1}
\dim H^0(Y, \Omega_Y^p (\log D))\le \dim H^0(\tilde \Delta, \Omega_{\tilde \Delta}^{p-1}(\log({D_0}|_{\tilde \Delta}+ {D_\infty}|_{\tilde \Delta})).
\end{equation}

$\bullet$ If $p=2$, then a global section $\sigma$ of $\Omega_{\tilde \Delta}^{1}(\log({D_0}|_{\tilde \Delta}+ {D_\infty}|_{\tilde \Delta})$ induces a relation
\[a_0 [D_0|_{\tilde \Delta}]+a_{\infty}[D_\infty|_{\tilde \Delta}]=0\in H^2(\tilde \Delta, \R)\]
where the $a_i$ are the respective residues, thanks to the residue theorem. If we restrict the above identity to $D_i\cap \tilde \Delta$, use the isomorphism $\pi|_{D_i}:D_i\to X$ and the relation \eqref{mero}, we find $a_i L|_{\Delta}=0 \in H^2(\Delta, \R)$, hence $a_i=0$ given our assumptions. Therefore, $\sigma$ is a holomorphic $1$-form on $\tilde \Delta$ and the natural map 
\[H^0(\tilde \Delta, \Omega_{\tilde \Delta}^1)\overset{\simeq}{\longrightarrow} H^0(\tilde \Delta, \Omega_{\tilde \Delta}^{1}(\log({D_0}|_{\tilde \Delta}+ {D_\infty}|_{\tilde \Delta})))\] 
is an isomorphism. Since $\tilde \Delta$ is a $\P^1$-bundle over $\Delta$, we have $\pi_1(\tilde \Delta)\simeq \pi_1(\Delta)$ hence $\dim H^0(\tilde \Delta, \Omega_{\tilde \Delta}^1)=\dim H^0(\Delta, \Omega_\Delta^1)=:d$ and we have established so far
\begin{equation}
\label{ineq 2}
\dim H^0(Y, \Omega_Y^p (\log D))\le d.
\end{equation}
We now distinguish two cases:
\smallskip

$(i)$ If $n=3$, then $\Delta$ is an elliptic curve hence $d=1$.  As the vector space on the LHS of \eqref{ineq 2} is non-zero (it contains the pullback of a trivialization of $K_X+\Delta$), we see that $\dim H^0(Y, \Omega_Y^2 (\log D))=1$ as asserted. 
\smallskip

$(ii)$ If $n>3$, then Lefschetz theorem guarantees that $\pi_1(\Delta)=\{1\}$. Thanks to \eqref{ineq 2}, we conclude 
$H^0(Y, \Omega_Y^2 (\log D))=0$. 

\medskip

 $\bullet$ From now on, we assume $p\ge 3$. We iterate our argument and consider the following exact sequence
\begin{equation}
\label{eq 3}
0\to \Omega_{\tilde \Delta}^{p-1}\to \Omega_{\tilde \Delta}^{p-1}(\log({D_0}|_{\tilde \Delta}+ {D_\infty}|_{\tilde \Delta}) \to \bigoplus_{i=0,\infty}\Omega^{p-2}_{D_i\cap \tilde \Delta}
\end{equation}
The projection map $\pi$ induces an isomorphism $D_i\cap \tilde \Delta \simeq \Delta$ while Lefschetz theorem shows that the restriction map $H^{k,0}(X)\to H^{k,0}(\Delta)$ is an isomorphism for $k<\dim \Delta$. Since $1\le p-2<n-2$, we get $0=H^{p-2,0}(X)\simeq H^{p-2,0}(\Delta)$ hence 
\begin{equation}
\label{eq 4}
H^0(D_i\cap \tilde \Delta, \Omega^{p-2}_{D_i\cap \tilde \Delta})=0.
\end{equation}
Recall that $\pi|_{\tilde \Delta}$ induces is a locally trivial $\P^1$-bundle $f:\tilde \Delta\to \Delta$ so that $ R^1f_*\cO_{\tilde \Delta}=0$. Therefore, we get an isomorphism 
\begin{equation}
\label{SS}
H^{p-1}(\tilde \Delta, \cO_{\tilde \Delta}) \simeq H^{p-1}(\Delta, \cO_\Delta).
\end{equation}
But as before, Lefschetz theorem combined with triviality of $K_\Delta$ yield 
\begin{equation}
\label{eq 5}
H^{0,p-1}(\Delta)\simeq
\begin{cases}
0 & \mbox{if} \, p<n-1\\
\C & \mbox{if} \, p=n-1.
\end{cases}
\end{equation}
Combining \eqref{eq 5} with \eqref{eq 3} and \eqref{eq 4}, we obtain that 
\begin{equation*}
\label{eq 6}
 H^0(\tilde \Delta, \Omega_{\tilde \Delta}^{p-1}(\log({D_0}|_{\tilde \Delta}+ {D_\infty}|_{\tilde \Delta})))
\simeq
\begin{cases}
0 & \mbox{if} \, p<n-1\\
\C & \mbox{if} \, p=n-1.
\end{cases}
\end{equation*}
Given \eqref{ineq 1} and that the pullback of a trivialization of $K_X+\Delta$ yields an non-zero element in $H^0(Y, \Omega^{n-1}(\log D))$, we conclude the proof of the lemma. 
\end{proof}

\subsection{Criterion for $Y$ to be Fano}
\begin{prop}
\label{Fano}
We have the following
\begin{enumerate}[(i)]
\item If $|a|<2$ and $|b|<m+1$, then $-K_Y$ is strictly nef. 
\item If additionally we have $a,b\ge 0$, then $-K_Y$ is ample. 
\end{enumerate}
\end{prop}

\begin{proof}
We start with the first item.
% and consider an irreducible curve $C\subset Y$. We need to show that $-K_Y\cdot C>0$. 
Recall from \eqref{log CY} that we have
\[-K_Y=\pi^*\Delta+D_0+D_\infty.\]
We claim that 
\begin{equation}
\label{ample}
-{K_Y}|_{D_i} \,\, \mbox{is ample for }\,\, i=0,\infty
\end{equation}
Indeed, $\pi|_{D_i}:D_i\to X$ is an isomorphism, so thanks to \eqref{mero} we are left to checking that $\Delta\pm L$ is ample. This is equivalent to having $2\pm a>0$ and $m+1\pm b>0$. 

\smallskip
Let us now finish the proof of the first item. Given \eqref{ample}, we need to show that given an irreducible curve $C\subset Y$ such that $C\not \subset D_0\cup D_\infty$, we have $-K_Y\cdot C>0$. If $C$ lives in a fiber of $\pi$, then $D_i\cdot C>0$ for $i=0,\infty$, hence $-K_Y\cdot C>0$. If $\pi(C)$ is a curve in $X$, then $\pi^*\Delta \cdot C>0$ as $\Delta$ is ample. Since $D_i\cdot C \ge 0$ by assumption, we conclude $-K_Y\cdot C>0$ and $-K_Y$ is stricly nef. 

\medskip

We move on to the second part of the lemma.
% and we assume from now on that $a=1$ and $b=0$. Since the bundle $L$ on $X=\P^1\times \P^m$ comes from $\P^1$ under the first projection, we get  $c_1(L)^2=0$ in $H^4(X,\R)$. Since $D_0$ and $D_\infty$ are disjoint, \eqref{mero} implies 
%\begin{equation}
%\label{vanishing}
%c_1(D_0+D_\infty)^2=0 \quad \mbox{in} \quad H^4(Y,\R).
%\end{equation} 
%
%\noindent
Let $V\subset Y$ be an irreducible subvariety of dimension $k \ge 2$. We are going to show that $(-{K_Y}|_{V}^k)>0$. We distinguish two cases. 

\smallskip

$\bullet$ If $k=n$, then $Y=V$. We have
{\footnotesize
\begin{eqnarray*}
(-K_Y^n)&=&\sum_{p=1}^n {n \choose p} (\pi^*\Delta)^{n-p}\cdot (D_0+D_\infty)^{p}\\
&=&\sum_{p=1}^n {n \choose p} \left[ (\pi^*\Delta|_{D_0})^{n-p} \cdot (\pi^*L|_{D_0})^{p-1}- (\pi^*\Delta|_{D_\infty})^{n-p} \cdot (\pi^*L|_{D_\infty})^{p-1}\right]\\
&=& \sum_{p=1}^n {n \choose p} (1+(-1)^{p-1}) (\Delta^{n-p}\cdot L^{p-1})\\
&\ge &2n (\Delta^{n-1}) >0
\end{eqnarray*}
}
where we have used  \eqref{mero}, the fact that the restriction of $\pi$ to $D_i$ induces an isomorphism onto $X$ and the nefness of $L$. 

\smallskip

$\bullet$ If $1<k<n$ the induced projection $\pi|_V:V\to X$ is generically finite onto its image $W:=\pi(V)$. Denote by $d$ its degree. Recall that thanks to \eqref{ample}, one can assume that $V\not \subset D_0\cup D_\infty$. In particular, ${D_i}|_V$ is an effective divisor in $V$. Similarly to the previous case, one can write
{\footnotesize
\begin{eqnarray*}
(-{K_Y}|_V^k)&=&\sum_{p=0}^k {k \choose p} (\pi^*\Delta|_V)^{k-p}\cdot ({D_0}|_V+{D_\infty}|_V)^{p}\\
&=&(\pi^*\Delta|_V^k )+\sum_{p=1}^k {n \choose p}\Big[ (\pi^*\Delta|_{D_0\cap V})^{k-p} \cdot (\pi^*L|_{D_0\cap V})^{p-1}-\\
&& (\pi^*\Delta|_{D_\infty\cap V})^{k-p} \cdot (\pi^*L|_{D_\infty\cap V})^{p-1}\Big]\\
&=& d(\Delta|_W^k)+d\sum_{p=1}^k {n \choose p} (1+(-1)^{p-1}) (\Delta|_W^{n-p}\cdot L|_W^{k-1-p})\\
&\ge &d(\Delta|_W^k) >0.
\end{eqnarray*}
}
All in all, Nakai-Moishezon criterion shows that $-K_Y$ is ample.
\end{proof}

\subsection{Fundamental group of $Y\setminus D$}
\begin{prop}
\label{SC}
Assume that $(m+1)a- 2b\neq 0$. Then $\pi_1(Y\setminus D)$ is finite of order dividing $(m+1)a-2b$. 
\end{prop}

\begin{rem}
\label{equi}
The condition $(m+1)a- 2b\neq 0$ is equivalent to $c_1(L)\notin \R c_1(\Delta)$. 
\end{rem}

\begin{proof}
Set $Y^\circ:=Y\setminus D$ and $X^\circ := X\setminus \Delta$. \\

{\it Step 1.} $\pi_1(X^\circ)$ is finite.

\noindent Set $E:=\cO_X(\Delta)$. Since $\Delta$ is ample, it is not a pencil hence Nori's theorem implies that $\pi_1(X^\circ)$ is isomorphic to $\pi_1(E^\times)$ where $E^\times$ is the complement of the zero section in the total space of $E$. Since the projection $E^\times \to X$ is a $\C^*$-bundle, the long exact sequence in homotopy yields an exact sequence
\[\pi_2(X)\overset{\eta}{\to} \pi_1(\C^*)\to \pi_1(E^\times) \to \pi_1(X)=1.\]
Moreover, since $X$ is simply connected, the natural map $\pi_2(X)\to H_2(X,\Z)$ is an isomorphism and the induced map $\eta:H_2(X,\Z)\to \Z$ is simply $\eta(\gamma)= (c_1(E)\cdot \gamma)$. It is not hard to see that $\mathrm{Im}(\eta)$ is equal to $\Z$ if $m$ is even, and $2\Z$ otherwise. In short, we have 
\[\pi_1(X^\circ)\simeq \pi_1(E^\times)=
\begin{cases}
\{1\} & \mbox{if} \,\,2|m \\
\Z/2\Z & \mbox{otherwise}.
\end{cases}
\]
In the case where $m$ is even, the universal cover of $X^\circ$ is induced by the cyclic cover of order two associated to $\Delta$ (whose Chern class is divisible by two). 
\bigskip

{\it Step 2.} The class $c_1(L)|_{X^\circ}\in H^2(X^\circ, \R)$ does not vanish. 

\noindent
Set $\ell=c_1(L)\in H^2(X,\R)$ and $\delta=c_1(\cO_X(\Delta))\in H^2(X,\R)$. Now, let $U$ be a small neighborhood of $\Delta\subset X$ such that there exists a retraction $U\to\Delta$. The long exact sequence in relative cohomology for the pair $(X,X^\circ)$ yields
 \[ H^2(X,X^\circ, \R)\overset{j}{\longrightarrow} H^2(X, \R)\overset{r_*}{\longrightarrow} H^2(X^\circ,\R)\]
 where $r_*$ is the application induced by restriction to the complement of $\Delta$. By excision, $H^2(X, X^\circ, \R)\simeq H^2(U, U\setminus \Delta, \R)$ and the latter space is isomorphic to $\R$ by Thom's isomorphism. Since $ 0\neq \delta \in \mathrm{Ker}(r_*)$, we get $\mathrm{Ker}(r_*)=\R \delta$. In particular, since $\ell \notin \R \delta$ (see Remark~\ref{equi}), we get $r_*(\ell)=\ell|_{X^\circ} \neq 0$, as desired.

\bigskip

{\it Step 3.} $\pi_1(Y^\circ)$ is finite.

\noindent
We first start by analyzing $H_2(X^\circ,\Z)$. The Gysin exact sequence in homology reads
\[H_1(\Delta, \Z)\to H_2(X^\circ, \Z)\overset{\iota_*}{\to} H_2(X,\Z)\overset{\rho}{\to} H_0(\Delta, \Z)\]
where $\iota: X\setminus \Delta \to X$ is the inclusion and $\rho$ should be thought as taking the intersection with $\Delta$. Write $H_2(X,\Z)\simeq H_2(\P^1,\Z)\oplus H_2(\P^m,\Z)$ and fix a generator $\alpha$ (resp. $\beta$) of $H_2(\P^1,\Z)$ (resp. $H_2(\P^m,\Z)$). Then 
\[\mathrm{Im}(\iota_*)=\Big\{\lambda \alpha+\mu \beta \, \Big| \, \lambda, \beta \in \Z, \, 2\lambda+(m+1)\mu=0\Big\}.\]
In particular, if we set $c:=(m+1)a-2b$, then the image of $\eta:H_2(X^\circ,\Z)\to \Z$ sending $\gamma=\lambda \alpha+\mu \beta$ to $(\ell \cdot \gamma)= \ell \lambda$ is 
\begin{equation}
\label{eta}
\mathrm{Im}(\eta)=
\begin{cases}
c \Z & \mbox{if} \,\, 2|m\\
\frac{c}{2} \Z & \mbox{otherwise}.
\end{cases}
\end{equation}

\medskip

At this point, we distinguish two cases. We start with the slightly easier case when $2|m$ so that $X^\circ$ is simply connected. Then, the long exact sequence in homotopy for the $\C^*$-bundle $Y^\circ\to X^\circ$ yields
  \[\pi_2(X^\circ)\to\pi_1(\C^*)\to \pi_1(Y^\circ) \to \pi_1(X^\circ)=1.\]
Since $X^\circ$ is simply connected, the leftmost map can be identified with 
\[\eta: H_2(X^\circ,\Z)\to \Z, \quad \eta(\gamma)=(\ell \cdot \gamma).\] Now \eqref{eta} shows that $\pi_1(Y^\circ)\simeq \Z/c\Z$. 

\smallskip
Now let us assume that $m$ is odd and consider the degree two universal cover $p:\widetilde X^\circ \to X^\circ$. Define $\widetilde Y^\circ=Y^\circ \times_{X^\circ} \widetilde X^\circ$ which is a $\C^*$-bundle over the simply connected space $\widetilde X^\circ$. We have a commutative diagram
\[
\begin{tikzcd}
\widetilde Y^\circ \arrow[d,"\widetilde \pi",swap] \arrow[r] & Y^\circ \arrow[d,"\pi"]\\
\widetilde X^\circ \arrow[r,"p"] & X^\circ
\end{tikzcd}
\]
Since $\widetilde X^\circ$ is simply connected, the long exact sequence in homotopy for $\widetilde \pi$ reads
  \[H_2(\widetilde X^\circ,\Z)\overset{\widetilde \eta}{\to}\pi_1(\C^*)\to \pi_1(\widetilde Y^\circ) \to1\]
  and $\widetilde \eta(\gamma)=(p^*\ell \cdot \gamma)$. Now since $p$ is étale of degree two, there is a well-defined pull-back map $p^*:H_2(X^\circ,\Z)\to H_2(\widetilde X^\circ, \Z)$ satisfying $p_*p^*=2 \mathrm{Id}_{H_2(X^\circ, \Z)}$. In particular, $\mathrm{Im}(p_*)\supset 2 H_2(X^\circ, \Z)$. Now the projection formula $(p^*\ell \cdot \gamma)=(\ell \cdot p_*\gamma)$ shows that $\mathrm{Im}(\widetilde \eta) \supset 2 \mathrm{Im}(\eta)=c\Z$. In particular, we have a surjection $\Z/c\Z \to \pi_1(Y^\circ)$ and the latter is indeed finite. 
\end{proof}

\subsection{Non-polystability}

We have the following
\begin{lem}
\label{non ps}
 If $c_1(L)\notin \R c_1(\Delta)$, the vector bundle $\Omega^1_Y(\log D)$ is not polystable, no matter what polarization $\alpha \in H^2(X, \R)$ we choose. 
 \end{lem}

\begin{proof}
Indeed, since $Y=\P(L\oplus \cO_X)$, there is a natural $\C^*$ action on $Y$ extending the usual $\C^*$ action in the fibers. This action preserves $D_0+D_\infty$ as well as $\pi^*\Delta$. In particular, it yields a non-zero vector field
\[v\in T_{Y}(-\log D),\]  
and since $H^0(Y,\Omega^1(\log D))=0$ by \eqref{no one form}, this prevents $\Omega^1(\log D)$ from being polystable thanks to the elementary Lemma~\ref{ps duality} below.
\end{proof}

\begin{rem}
Another way to think of $v$ is through the exact sequence
\[0\to T_{Y/X}(-\log D)\to T_Y(-\log D)\to \pi^*T_X(-\log \Delta)\to 0. \]
Indeed, the rank one bundle $T_{Y/X}(-\log D)$ has trivial determinant hence is trivial and the first arrow $\cO_X\to T_Y(-\log D)$ is nothing but morphism induced by $v$. 
 \end{rem}
 
\begin{lem}
\label{ps duality}
Let $X$ be a compact Kähler manifold of dimension $n$, let $\alpha$ be a Kähler class and let $E$ be a vector bundle on $X$ such that $c_1(E)\cdot \alpha^{n-1}=0$.  Assume that $E$ is polystable with respect to $\alpha$. Then
\[H^0(X,E)\simeq H^0(X, E^*).\]

\end{lem}

\begin{proof}
We first observe that if $L$ is a line bundle with $c_1(L)\cdot \alpha^{n-1}=0$ then either $L$ is trivial or $H^0(X,L)=H^0(X,L^*)=0$. Now, decompose 
\[E=\cO_X^{\otimes r} \oplus \bigoplus_{i\in I} L_i \oplus \bigoplus_{j\in J} F_j\]
where the $L_i$'s are non-trivial line bundles of slope zero and the $F_j$'s are stable vector bundles of slope zero and of rank at least two. In particular, $H^0(X,L_i)=H^0(X,L_i^*)=0$ and $H^0(X,F_j)=H^0(X,F_j^*)=0$. 
It follows that 
\[H^0(X, E)\simeq \C^r\simeq H^0(X, E^*),\]
hence the lemma. 
\end{proof}

We can now prove Theorem~\ref{thm ex}.

\begin{proof}[Proof of Theorem~\ref{thm ex}]
We distinguish two cases bases on the parity of $n$.

{\it Case 1.} If $n$ is even, set $m=n-2$, $(a,b)=(1, \frac m2)$ and $(Z,B):=(Y,D)$. Then $(i)$ is proved in Proposition~\ref{Fano}, $(ii)$ follows from Proposition~\ref{SC}, $(iii)$ comes from the combination of Lemma~\ref{no one form} and Lemma~\ref{p forms} while $(iv)$ is proved in the elementary Lemma~\ref{non ps}. \\

{\it Case 2.} If $n$ is odd, set $m=n-2$, $(a,b)=(1, \frac {m-1}2)$. Consider the cyclic cover of degree two $p:X'\to X$ associated to $\Delta$ and set $Y':=Y\times_X X'$ which is nothing but $\mathbb P(p^*L\oplus \cO_{X'})$, coming with a degree two cover $q:Y'\to Y$ ramified along $D$. So if one sets $D':=q^{-1}(D)=q^*D$, one has $K_{Y'}+D'=q^*(K_Y+D)=0$ and, in particular, $Y'$ is Fano. The computations at the end of the proof of Proposition~\ref{SC} show that $Y'\setminus D'$ is simply connected. Moreover, $g$ induces an isomorphism $g^*:H^0(Y, \Omega_Y^k(\log D))\to H^0(Y', \Omega_{Y'}^k(\log D'))$ for any $k$ thanks to Lemma~\ref{no ram}. The fact that $T_{Y'}(-\log D')$ is not polystable is entirely similar to the previous case, since that vector bundle admits a non-zero section (coming from the $\C^*$ action in the fibers of $Y'\to X'$) but its dual does not. So one take $(Z,B):=(Y',D')$, which ends the proof of the theorem.
\end{proof}

\appendix

\section{Covers and blowups}
\label{app A}
\subsection{Covers}
In this brief section, we recall what kind of pairs $(Y,\Delta)$ arise as the source of a cover $f:(Y,\Delta)\to (X,D)$ which is étale way from $D$,  where $(X,D)$ is log smooth. To that end, we will make use of the following notion. 

\begin{defi}
\label{orb pair}
Let $Y$ be a normal complex variety and let $\Delta$ be a reduced Weil divisor on $Y$.  We say that the pair $(Y,\Delta)$ is an orbifold pair if for any $y\in Y$, there is an analytic open set $U$ containing $y$ and a finite Galois cover $p:V\to U$ such that $V$ is smooth, $p$ is quasi-étale over the complement of $\Delta\cap U$ and $p^{-1}(\Delta\cap U)$ has simple normal crossings. 
\end{defi}

The second condition means that the codimension one component of the branching locus of $p$ is contained in $\Delta$. Note that if $(Y,\Delta)$ is an orbifold pair, then $Y$ has at most quotient singularities.  \\

In the Main Setup, let $f:(Y,\Delta)\to (X,D)$ be a cover étale away from $D$ with $Y$ normal, i.e. $f$ corresponds to a finite index subgroup of $\pi_1(X\setminus D)$.  Although $Y$ is singular in general, its singularities are as mild as possible. More precisely, Abhyankar's lemma gives the following, see e.g. Exposé XIII, \textsection~5 Appendice 1, Proposition~5.2 in \cite{SGA1} or also \cite[Theorem~2.3]{KollarBookSing}.
%We set $\Delta:=f^{-1}(D)$ so that $K_Y+\Delta=f^*(K_X+D)$. 

\begin{lem}
\label{cover orb}
The pair $(Y,\Delta)$ is an orbifold pair.
\end{lem}

\begin{rem}
Of course we have a bit better since $Y\setminus \Delta$ is smooth by construction. Although we will not use it later, the proof will show additionally that $(Y,\Delta)$ has trivial isotropy groups in codimension one. That is, the local covers $p:V\to U$ from Definition~\ref{orb pair} are quasi-étale.
\end{rem}

\begin{proof}
We pick $x\in D$ and a coordinate chart $U$ defined near $x$ such that $U\cap D=(z_1\cdots z_k=0)$. Set $m_i$ to be the ramification order of $f$ along $(z_i=0)$, and consider the ramified cover $g:\C^n\to \C^n$ defined by $g(z)=(z_1^{m_1}, \ldots, z_k^{m_k}, z_{k+1}, \ldots, z_n)$. Set $V:=g^{-1}(U)$, $Y_U:=f^{-1}(U)$ and define $Y_V$ to be the normalization of $Y_U\times_U  V$ so that we have a cartesian square
\begin{equation}
\label{square}
\begin{tikzcd}
Y_V \arrow[r,"p"] \arrow[d,"h", swap] & Y_U \arrow[d] \arrow[r,hook] & Y \arrow[d,"f"]\\
V \arrow[r,"g"] & U \arrow[r, hook]& X
\end{tikzcd}
\end{equation}
It is not hard to see that both $h$ and $p$ are étale in codimension one.  Since $V$ is smooth, $h$ must be étale by purity of branch locus, hence $Y_V$ is smooth too and the maps $p:Y_V\to Y_U$ provide the desired uniformizing charts. Indeed, if we set $\Delta:=f^{-1}(D)$,  then $p^{-1}(\Delta\cap Y_U)=h^{-1}(g^{-1}(D\cap U))$. But $g^{-1}(D\cap U)$ is clearly SNC and $h$ is étale, hence $p^{-1}(\Delta\cap Y_U)$ is SNC as well. 
\end{proof}

Let $(Y,\Delta)$ be an orbifold pair. We define $Y^\circ:=(Y,\Delta)_{\rm reg}$ to be the Zariski open set of points in a neighborhood of which the pair $(Y,\Delta)$ is log smooth (i.e. $Y$ is smooth and $\Delta$ is SNC). Set $\Delta^\circ:=\Delta|_{Y^\circ}$. Since $Y$ is normal, the complement of $Y^\circ$ has codimension at least two in $Y$. We denote by $j:Y^\circ \to Y$ the open immersion.   

Let $k\in [0,n]$ be a nonnegative integer, where $n=\dim Y$. We define the sheaf of reflexive logarithmic $k$-form by $\Omega_Y^{[k]}(\log \Delta):=j_*\Omega^k_{Y^\circ}(\log \Delta^\circ)$. By definition this is a reflexive sheaf on $Y$ but one can say more.

\begin{lem}
\label{iso}
The sheaf $\Omega_Y^{[k]}(\log \Delta)$ coincides with the sheaf of {\it orbifold} logarithmic $k$-forms. Moreover, the differential of $f$ induces an isomorphism of $\cO_Y$-modules 
\[f^*: f^*\Omega^k_X(\log D)\to \Omega_Y^{[k]}(\log \Delta).\]
In particular, $\Omega_Y^{[k]}(\log \Delta)$ is locally free. 
\end{lem}

\begin{proof}
Let $p:V\to U$ be a uniformizing chart as in Definition~\ref{orb pair}. Set $U^\circ:=U\cap Y^\circ$, $V^\circ:=p^{-1}(U^\circ)$ and $\Delta_V:=p^{-1}(\Delta\cap U)$. If $\sigma$ is a reflexive logarithmic $k$-form on $U$, then it is uniquely determined by its restriction $\sigma|_{U^\circ}\in H^0(U^\circ, \Omega^k_{Y^\circ}(\log \Delta^\circ))$. Now, the pullback $p^*\sigma|_{U^\circ}$ yields an element in $H^0(V^\circ, \Omega^k_V(\log \Delta_V))$. Since $\Omega^k_V(\log \Delta_V)$ is a vector bundle and $V\setminus V^\circ$ has codimension at least two, $p^*\sigma|_{U^\circ}$ extends holomorphically across $V\setminus V^\circ$. That is, $\sigma|_{U^\circ}$ is an orbifold logarithmic $k$-form.

Let us now get to the second claim. Define $X^\circ:=X\setminus D_{\rm sing}$, $D^\circ:=D\setminus D_{\rm sing}$, $Y^\circ:=f^{-1}(X^\circ)$, $\Delta^{\circ}:=f^{-1}(D^\circ)$, and $f^\circ:=f|_{Y^\circ}$. The complements $X\setminus X^\circ$ (resp. $Y\setminus Y^\circ$) have codimension at least two in $X$ (resp. $Y$). Since the only finite étale covers of $\mathbb D^*\times \mathbb D^{n-1}$ are given by $\mathbb D^*\times \mathbb D^{n-1} \ni (z,\underline z)\mapsto (z^k, \underline z)$ up to isomorphism of covers, it follows that $Y^\circ$ and $\Delta^\circ$ are smooth and that $f^\circ$ induces an isomorphism $(f^\circ)^*\Omega_{X^\circ}^1(\log D^\circ)\to\Omega_{Y^\circ}^1(\log \Delta^\circ)$. By reflexivity of $f^*\Omega^1_X(\log D)$ and $\Omega_Y^{[1]}(\log \Delta)$, the above isomorphism extends uniquely to an isomorphism $f^*\Omega^1_X(\log D)\to \Omega_Y^{[1]}(\log \Delta)$. The lemma follows. 
\end{proof}
%
%The statement is local on $X$, hence one can work on an open set $U\subset X$ as in the diagram \eqref{square}. In order to lighten notation we identify $D$ and $D|_U$ in the following. A explicit computation shows that the differential of $g$ induces an isomorphism of vector bundles 
%\[g^*\Omega^k_U(\log D)\to \Omega_V^k(\log g^{-1}(D)).\] 
%Since $h$ is étale we get an isomorphism $h^*g^*\Omega^k_U(\log D)\to \Omega_{Y_V}^k(\log h^{-1}(g^{-1}(D)))$. Now we have established in the above paragraph that the differential of $p$ induces an (injective) sheaf morphism
%\[p^*\Omega_{Y_U}^{[k]}(\log f^{-1}(D))\to \Omega_{Y_V}^k(\log h^{-1}(g^{-1}(D)))\]

\subsection{Behavior under special blow-ups}
 
 Let $(X,D=\sum_{i\in I} D_i)$ be a log smooth pair such that $K_X+D\sim \cO_X$. A strata is a connected component $Z$ of an intersection of the form $\bigcap_{j\in J} D_j$ for some $\emptyset \neq J\subset I$. We have the following elementary well-known lemma: 
 
 \begin{lem}
 \label{finite covers}
 Let $Z\subset D$ be a strata and let $\pi : \tX \to X$ be the blow-up of $Z$. Set $\tD:=\pi^{-1}(D)$. Then we have
 \begin{enumerate}[(i)]
 \item $(\tX, \tD)$ is log smooth and $K_{\tX}+\tD\sim \cO_{\tX}$. 
 \item For any integer $p\ge 1$, there is a well-defined pull-back map
 \[\pi^*: H^0( X, \Omega_X^p(\log D))\to H^0( \tX, \Omega_{\tX}^p(\log \tD))\]
 and the latter map is an isomorphism. 
 \item Given a finite cover $f:(Y,\Delta)\to (X,D)$ étale away from $D$, define $\widetilde Y$ to be the normalization of the component of $\tX \times_X Y$ which dominates $\tX$, so that we have a commutative diagram
 \[
 \begin{tikzcd} 
 \tY \arrow[r, "\mu"] \arrow[d, "g"]& Y \arrow[d, "f"]\\
 \tX \arrow[r, "\pi"] & X
 \end{tikzcd}
 \]
 For any integer $p\ge 1$, there is a well-defined pull-back map 
   \[\mu^*: H^0( Y, \Omega_Y^{[p]}(\log \Delta))\to H^0( \tY, \Omega_{\tY}^{[p]}(\log \tDe))\]
where $\tDe:=\mu^{-1}(\Delta)$, and the latter map is an isomorphism. Moreover, any finite cover $\tY\to \tX$ étale away from $\tD$ with $\tY$ normal is induced by a cover $Y\to X$ from this construction.
 \end{enumerate}
 \end{lem}
 
 \begin{rem}
 \label{all bir}
 The statement $(ii)$ and its proof remain valid for any birational morphism $\widetilde X\to X$. 
 \end{rem}
 
 \begin{proof}
 $(i)$ Up to relabeling, one can assume that $Z$ is a connected component of $\bigcap_{i=1}^k D_i$. In particular, it has codimension $k$. Without loss of generality, one can assume that $k\ge 2$ (otherwise there is nothing to prove). Let $E$ be the exceptional divisor of $\pi$ and let $\tD_i$ be the strict transform of $D_i$. For $i=1\dots k$, we have $\pi^*D_i=\tD_i+E$ so that
 \begin{eqnarray*}
 K_{\tX}+\tD=K_{\tX}+\sum_{i\in I}\tD_i+E&=&\pi^*K_X+(k-1)E+\sum_{i=1}^k(\pi^*D_i-E)+\sum_{i>k} \pi^*D_i+E\\
 &=&\pi^*(K_X+D) = 0.
 \end{eqnarray*}
$(ii)$ is classical. Let us first check that $\pi^*$ is well-defined. Fix a local chart $U$ of some fixed point $p\in Z$ so that $D\cap U=(z_1\ldots z_r=0)$. For each $i=1, \ldots, r$, the function $\pi^*z_i$ on $V:=\pi^{-1}(U)$ vanishes at most on $\tD\cap V$. Pick a component $\tD_j$ of $\tD$ such that $\pi^*z_i$ vanishes along $\tD_j \cap V$. At a general point of $\tD_j \cap V$, one can find coordinates $(w_1, \ldots, w_n)$ such that $\tD_j=(w_1=0)$ and $\pi^*z_i=h w_1^{m_1}$ where $h$ is non-vanishing and $m_1\ge 1$ is an integer. In particular, $\pi^*\frac{dz_i}{z_i}$ has at most logarithmic poles along $\tD_j \cap V$.  This shows that $\pi^*$ in the statement is well-defined.
%Fix $p\in Z$ and set $I'=\{i\in I, p\in D_i\} \supset \{1, \ldots, k\}$. One can find a set of coordinates $(w_i)$ defined on a neighborhood $U$ of $p$ such that $D_i\cap U=(w_i=0)$ for $i\in I'$. Without loss of generality, one can assume that $I'=\{1, \ldots, k+s\}$ for some $s\ge 0$ and $Z\cap V=\cap_{i=1}^k (w_i=0)$. Next, given $q\in \pi^{-1}(p)\subset E$, one can find a set of coordinates $(z_i)$ defined in a neighborhood $V$ of $q$ and an index $j\in \{1, \ldots, k\}$ such that $E\cap V=(z_j=0)$, $\tD_j\cap V=\emptyset$ and $\tD_i \cap V=(z_i=0)$ for $i\in \{1, \ldots, k+s\}\setminus \{j\}$. Moreover, the map $\pi$ reads as follows
% \[\pi(z_1, \ldots, z_n)=(z_1z_j, \ldots, z_{j-1}z_j, z_j, z_{j+1}z_j, \ldots, z_{k}z_j, z_{k+1}, \ldots, z_n).\]
% In particular, for any $\ell \in \{1, \ldots, k+s\}$, the meromorphic $1$-form $\pi^*\frac{dw_\ell}{w_\ell}$ on $V$ lies in  $H^0(V,\Omega_{\tX}^1(\log(E+\tD_\ell))\subset H^0(V, \Omega_{\tX}^1(\log \tD))$. This shows that the map $\pi^*$ in the statement of the lemma is well-defined. 
 It is clearly injective. In order to see that it is surjective, pick an arbitrary element $\sigma \in H^0(\tilde X, \Omega_{\tX}^p(\log \tD))$. The restriction $\sigma|_{\pi^{-1}(X\setminus Z)}$ can be seen via $\pi|_{\pi^{-1}(X\setminus Z)}^{-1}$ as an element $\tau^\circ \in H^0(X\setminus Z, \Omega_X^p(\log D))$, which extends across $Z$ to an element $\tau\in H^0( X, \Omega_X^p(\log D))$ by Hartog's. We have $\pi^*\tau =\sigma$ on $\pi^{-1}(X\setminus Z)$, hence everywhere. 
 
 As for $(iii)$, let us start with the last claim. One can see $X\setminus D$ as a dense Zariski open subset of either  $X$ or $\tX$. Now any finite (étale) cover $Y^\circ \to X\setminus D$ with $Y^\circ$ normal uniquely extends to a finite cover $Y\to X$ (resp. $\widetilde Y \to \tX$) with $Y, \widetilde Y$ normal. This shows the claim. As for the remaining property, once we show that $\mu^*$ is well-defined, it will be an isomorphism for the same reason as in (2). The statement is local on $Y$, so we can work on a small open set $V\subset Y$ and consider $\sigma \in H^0(V,\Omega_{Y}^{[p]}(\log \Delta))$. By Lemma~\ref{iso}, there exists $\tau \in H^0(f(V),\Omega_{X}^{p}(\log D))$ such that $\sigma=f^*\tau$. By (2), $\pi^*\tau\in H^0(\pi^{-1}(f(V)), \Omega_{\tX}^p(\log \tD))$, hence $\mu^*\sigma=g^*\pi^*\tau\in H^0(\mu^{-1}(V), \Omega_{\tY}^{[p]}(\log \tDe))$ (e.g. it follows from the argument in the proof of Lemma~\ref{iso}). The lemma is now proved. 
 \end{proof}

\section{Tables of representations}
\label{appendix code}
\subsection{Dimension 6}
{\footnotesize
\subsubsection{$SL_2$ on $S^5\C^2$}
$\,$
\vspace{2mm}

\begin{lstlisting}
SL2 = WeylCharacterRing("A1", style="coroots")
V = SL2(5,0)
print(V.degree())
for k in range(V.degree()+1): print(k, V.exterior_power(k))

6
0 A1(0)
1 A1(5)
2 A1(0) + A1(4) + A1(8)
3 A1(3) + A1(5) + A1(9)
4 A1(0) + A1(4) + A1(8)
5 A1(5)
6 A1(0)
\end{lstlisting}

\subsubsection{$SL_3$ on $S^2\C^3$}
$\,$
\vspace{2mm}

\begin{lstlisting}
SL3 = WeylCharacterRing("A2", style="coroots")
W = SL3(2,0)
print(W.degree())
for k in range(W.degree()+1): print(k, W.exterior_power(k))

6
0 A2(0,0)
1 A2(2,0)
2 A2(2,1)
3 A2(0,3) + A2(3,0)
4 A2(1,2)
5 A2(0,2)
6 A2(0,0)
\end{lstlisting}

\subsubsection{$SL_2\times SL_3$ on $\C^2\otimes\C^3$}
$\,$
\vspace{2mm}

\begin{lstlisting}
R = WeylCharacterRing("A1xA2", style="coroots")
C = R(1,1,0)
print(C.degree())
for k in range(C.degree()+1): print(k, C.exterior_power(k))

6
0 A1xA2(0,0,0)
1 A1xA2(1,1,0)
2 A1xA2(2,0,1) + A1xA2(0,2,0)
3 A1xA2(1,1,1) + A1xA2(3,0,0)
4 A1xA2(2,1,0) + A1xA2(0,0,2)
5 A1xA2(1,0,1)
6 A1xA2(0,0,0)
\end{lstlisting}

\subsubsection{$SL_2\times SO_3$ on $\C^2\otimes \mathfrak{so}_3$}
$\,$
\vspace{2mm}

\begin{lstlisting}
S = WeylCharacterRing("A1xA1", style="coroots")
G = S(1,2)
print(G.degree())
for k in range(G.degree()+1): print(k, G.exterior_power(k))

6
0 A1xA1(0,0)
1 A1xA1(1,2)
2 A1xA1(0,0) + A1xA1(2,2) + A1xA1(0,4)
3 A1xA1(1,2) + A1xA1(1,4) + A1xA1(3,0)
4 A1xA1(0,0) + A1xA1(2,2) + A1xA1(0,4)
5 A1xA1(1,2)
6 A1xA1(0,0)
\end{lstlisting}

\subsection{Dimension $7$}

\subsubsection{$SL_2$ on $S^6\C^2$}
$\,$
\vspace{2mm}

\begin{lstlisting}
SL2 = WeylCharacterRing("A1", style="coroots")
Z = SL2(6,0)
print(Z.degree())
for k in range(Z.degree()+1): print(k, Z.exterior_power(k))
print(Z.symmetric_power(2))

7
0 A1(0)
1 A1(6)
2 A1(2) + A1(6) + A1(10)
3 A1(0) + A1(4) + A1(6) + A1(8) + A1(12)
4 A1(0) + A1(4) + A1(6) + A1(8) + A1(12)
5 A1(2) + A1(6) + A1(10)
6 A1(6)
7 A1(0)

A1(0) + A1(4) + A1(8) + A1(12)
\end{lstlisting}

\subsection{Dimension $8$}

\subsubsection{$SL_2$ on $S^7\C^2$}
$\,$
\vspace{2mm}

\begin{lstlisting}
SL2 = WeylCharacterRing("A1", style="coroots")
H=SL2(7,0)
print(H.degree())
for k in range(H.degree()+1): print(k, H.exterior_power(k))

8
0 A1(0)
1 A1(7)
2 A1(0) + A1(4) + A1(8) + A1(12)
3 A1(3) + A1(5) + A1(7) + A1(9) + A1(11) + A1(15)
4 A1(0) + 2*A1(4) + 2*A1(8) + A1(10) + A1(12) + A1(16)
5 A1(3) + A1(5) + A1(7) + A1(9) + A1(11) + A1(15)
6 A1(0) + A1(4) + A1(8) + A1(12)
7 A1(7)
8 A1(0)
\end{lstlisting}

\subsubsection{$SL_2\times SL_4$ on $\C^2\otimes\C^4$}
$\,$
\vspace{2mm}

\begin{lstlisting}
F = WeylCharacterRing("A1xA3", style="coroots")
L = F(1,1,0,0)
print(L.degree())
for k in range(L.degree()+1): print(k, L.exterior_power(k))

8
0 A1xA3(0,0,0,0)
1 A1xA3(1,1,0,0)
2 A1xA3(2,0,1,0) + A1xA3(0,2,0,0)
3 A1xA3(1,1,1,0) + A1xA3(3,0,0,1)
4 A1xA3(2,1,0,1) + A1xA3(4,0,0,0) + A1xA3(0,0,2,0)
5 A1xA3(1,0,1,1) + A1xA3(3,1,0,0)
6 A1xA3(2,0,1,0) + A1xA3(0,0,0,2)
7 A1xA3(1,0,0,1)
8 A1xA3(0,0,0,0)
\end{lstlisting}

\subsubsection{$SL_2\times SL_2$ on $\C^2\otimes S^3\C^2$}
$\,$
\vspace{2mm}

\begin{lstlisting}
S = WeylCharacterRing("A1xA1", style="coroots")
M = S(1,4)
M.degree()
for k in range(M.degree()+1): print(k, M.exterior_power(k))
print(M.symmetric_power(2))

8
0 A1xA1(0,0)
1 A1xA1(1,3)
2 A1xA1(2,0) + A1xA1(2,4) + A1xA1(0,2) + A1xA1(0,6)
3 A1xA1(1,1) + A1xA1(1,3) + A1xA1(1,5) + A1xA1(1,7) + A1xA1(3,3)
4 A1xA1(0,0) + A1xA1(2,2) + A1xA1(2,4) + A1xA1(2,6) + A1xA1(4,0) + 2*A1xA1(0,4) + A1xA1(0,8)
5 A1xA1(1,1) + A1xA1(1,3) + A1xA1(1,5) + A1xA1(1,7) + A1xA1(3,3)
6 A1xA1(2,0) + A1xA1(2,4) + A1xA1(0,2) + A1xA1(0,6)
7 A1xA1(1,3)
8 A1xA1(0,0)

A1xA1(0,0) + A1xA1(2,2) + A1xA1(2,6) + A1xA1(0,4)
\end{lstlisting}

\subsubsection{$SL_2\times Sp_4$ on $\C^2\otimes \C^4$}
$\,$
\vspace{2mm}

\begin{lstlisting}
T = WeylCharacterRing("A1xC2", style="coroots")
N = T(1,1,0)
N.degree()
for k in range(N.degree()+1): print(k, N.exterior_power(k))
print(N.symmetric_power(2))

8
0 A1xC2(0,0,0)
1 A1xC2(1,1,0)
2 A1xC2(2,0,0) + A1xC2(2,0,1) + A1xC2(0,2,0)
3 A1xC2(1,1,0) + A1xC2(1,1,1) + A1xC2(3,1,0)
4 A1xC2(0,0,0) + A1xC2(2,0,1) + A1xC2(2,2,0) + A1xC2(4,0,0) + A1xC2(0,0,1) + A1xC2(0,0,2)
5 A1xC2(1,1,0) + A1xC2(1,1,1) + A1xC2(3,1,0)
6 A1xC2(2,0,0) + A1xC2(2,0,1) + A1xC2(0,2,0)
7 A1xC2(1,1,0)
8 A1xC2(0,0,0)

A1xC2(0,0,0) + A1xC2(2,2,0) + A1xC2(0,0,1)
\end{lstlisting}

\subsection{Dimension $9$}

\subsubsection{$SL_2$ on $S^8\C^2$}
$\,$
\vspace{2mm}

\begin{lstlisting}
SL2 = WeylCharacterRing("A1", style="coroots")
V = SL2(8,0)
print(V.degree())
for k in range(V.degree()+1): print(k, V.exterior_power(k))
V.symmetric_power(2)

9
0 A1(0)
1 A1(8)
2 A1(2) + A1(6) + A1(10) + A1(14)
3 A1(2) + 2*A1(6) + A1(8) + A1(10) + A1(12) + A1(14) + A1(18)
4 A1(0) + 2*A1(4) + A1(6) + 2*A1(8) + A1(10) + 2*A1(12) + A1(14) + A1(16) + A1(20)
5 A1(0) + 2*A1(4) + A1(6) + 2*A1(8) + A1(10) + 2*A1(12) + A1(14) + A1(16) + A1(20)
6 A1(2) + 2*A1(6) + A1(8) + A1(10) + A1(12) + A1(14) + A1(18)
7 A1(2) + A1(6) + A1(10) + A1(14)
8 A1(8)
9 A1(0)

A1(0) + A1(4) + A1(8) + A1(12) + A1(16)
\end{lstlisting}

\subsubsection{$SL_3\times SL_3$ on $\C^3\otimes \C^3$}
$\,$
\vspace{2mm}

\begin{lstlisting}
P = WeylCharacterRing("A2xA2", style="coroots")
Q = P(1,0,1,0)
Q.degree()
for k in range(Q.degree()+1): print(k, Q.exterior_power(k))

9
0 A2xA2(0,0,0,0)
1 A2xA2(1,0,1,0)
2 A2xA2(0,1,2,0) + A2xA2(2,0,0,1)
3 A2xA2(1,1,1,1) + A2xA2(3,0,0,0) + A2xA2(0,0,3,0)
4 A2xA2(1,0,2,1) + A2xA2(0,2,0,2) + A2xA2(2,1,1,0)
5 A2xA2(0,1,1,2) + A2xA2(2,0,2,0) + A2xA2(1,2,0,1)
6 A2xA2(0,3,0,0) + A2xA2(1,1,1,1) + A2xA2(0,0,0,3)
7 A2xA2(1,0,0,2) + A2xA2(0,2,1,0)
8 A2xA2(0,1,0,1)
9 A2xA2(0,0,0,0)
\end{lstlisting}

\subsubsection{$SL_3\times SO_3$ on $\C^3\otimes \mathfrak{so}_3$}
$\,$
\vspace{2mm}

\begin{lstlisting}
E = WeylCharacterRing("A2xA1", style="coroots")
O = E(1,0,2)
print(O.degree())
for k in range(O.degree()+1): print(k, O.exterior_power(k))

9
0 A2xA1(0,0,0)
1 A2xA1(1,0,2)
2 A2xA1(0,1,0) + A2xA1(0,1,4) + A2xA1(2,0,2)
3 A2xA1(1,1,2) + A2xA1(1,1,4) + A2xA1(3,0,0) + A2xA1(0,0,2) + A2xA1(0,0,6)
4 A2xA1(1,0,2) + A2xA1(1,0,4) + A2xA1(1,0,6) + A2xA1(0,2,0) + A2xA1(0,2,4) + A2xA1(2,1,2)
5 A2xA1(0,1,2) + A2xA1(0,1,4) + A2xA1(0,1,6) + A2xA1(2,0,0) + A2xA1(2,0,4) + A2xA1(1,2,2)
6 A2xA1(0,3,0) + A2xA1(1,1,2) + A2xA1(1,1,4) + A2xA1(0,0,2) + A2xA1(0,0,6)
7 A2xA1(1,0,0) + A2xA1(1,0,4) + A2xA1(0,2,2)
8 A2xA1(0,1,2)
9 A2xA1(0,0,0)
\end{lstlisting}

\subsection{Dimension $10$}

\subsubsection{$SL_2$ on $S^9\C^2$}
$\,$
\vspace{2mm}

\begin{lstlisting}
SL2 = WeylCharacterRing("A1", style="coroots")
V = SL2(9,0)
print(V.degree())
for k in range(V.degree()+1): print(k, V.exterior_power(k))
V.symmetric_power(2)

10
0 A1(0)
1 A1(9)
2 A1(0) + A1(4) + A1(8) + A1(12) + A1(16)
3 A1(3) + A1(5) + A1(7) + 2*A1(9) + A1(11) + A1(13) + A1(15) + A1(17) + A1(21)
4 2*A1(0) + 2*A1(4) + A1(6) + 3*A1(8) + A1(10) + 3*A1(12) + A1(14) + 2*A1(16) + A1(18) + A1(20) + A1(24)
5 A1(1) + A1(3) + 2*A1(5) + 2*A1(7) + 3*A1(9) + 2*A1(11) + 2*A1(13) + 2*A1(15) + 2*A1(17) + A1(19) + A1(21) + A1(25)
6 2*A1(0) + 2*A1(4) + A1(6) + 3*A1(8) + A1(10) + 3*A1(12) + A1(14) + 2*A1(16) + A1(18) + A1(20) + A1(24)
7 A1(3) + A1(5) + A1(7) + 2*A1(9) + A1(11) + A1(13) + A1(15) + A1(17) + A1(21)
8 A1(0) + A1(4) + A1(8) + A1(12) + A1(16)
9 A1(9)
10 A1(0)

A1(2) + A1(6) + A1(10) + A1(14) + A1(18)
\end{lstlisting}

\subsubsection{$SL_3$ on $S^3\C^3$}
$\,$
\vspace{2mm}

\begin{lstlisting}
SL3 = WeylCharacterRing("A2", style="coroots")
Z = SL3(1,0)
A=Z.symmetric_power(3)
print(A.degree())
for k in range(A.degree()+1): print(k, A.exterior_power(k))
A.symmetric_power(2)

10
0 A2(0,0)
1 A2(3,0)
2 A2(0,3) + A2(4,1)
3 A2(0,0) + A2(2,2) + A2(3,3) + A2(6,0)
4 A2(3,0) + A2(0,6) + A2(2,2) + A2(3,3) + A2(5,2)
5 A2(0,3) + A2(3,0) + A2(1,4) + A2(4,1) + A2(2,5) + A2(5,2)
6 A2(0,3) + A2(2,2) + A2(2,5) + A2(3,3) + A2(6,0)
7 A2(0,0) + A2(0,6) + A2(2,2) + A2(3,3)
8 A2(3,0) + A2(1,4)
9 A2(0,3)
10 A2(0,0)

A2(2,2) + A2(6,0)
\end{lstlisting}

\subsubsection{$SL_4$ on $S^2\C^4$}
$\,$
\vspace{2mm}

\begin{lstlisting}
SL4 = WeylCharacterRing("A3", style="coroots")
X = SL4(1,0,0)
Y=X.symmetric_power(2)
print(Y.degree())
for k in range(Y.degree()+1): print(k, Y.exterior_power(k))
Y.symmetric_power(2)

10
0 A3(0,0,0)
1 A3(2,0,0)
2 A3(2,1,0)
3 A3(0,3,0) + A3(3,0,1)
4 A3(1,2,1) + A3(4,0,0)
5 A3(0,2,2) + A3(2,2,0)
6 A3(0,0,4) + A3(1,2,1)
7 A3(1,0,3) + A3(0,3,0)
8 A3(0,1,2)
9 A3(0,0,2)
10 A3(0,0,0)

A3(0,2,0) + A3(4,0,0)
\end{lstlisting}

\subsubsection{$SL_5$ on $\Lambda^2\C^5$}
$\,$
\vspace{2mm}

\begin{lstlisting}
SL5 = WeylCharacterRing("A4", style="coroots")
V= SL5(1,0,0,0)
W=V.exterior_power(2)
W.degree()
for k in range(W.degree()+1): print(k, W.exterior_power(k))
W.symmetric_power(2)

10
0 A4(0,0,0,0)
1 A4(0,1,0,0)
2 A4(1,0,1,0)
3 A4(0,0,2,0) + A4(2,0,0,1)
4 A4(1,0,1,1) + A4(3,0,0,0)
5 A4(0,1,0,2) + A4(2,0,1,0)
6 A4(0,0,0,3) + A4(1,1,0,1)
7 A4(1,0,0,2) + A4(0,2,0,0)
8 A4(0,1,0,1)
9 A4(0,0,1,0)
10 A4(0,0,0,0)

A4(0,0,0,1) + A4(0,2,0,0)
\end{lstlisting}

\subsubsection{$SL_2\times SL_5$ on $\C^2\otimes \C^5$}
$\,$
\vspace{2mm}

\begin{lstlisting}
S25=WeylCharacterRing("A1xA4", style="coroots")
B=S25(1,1,0,0,0)
B.degree()
for k in range(B.degree()+1): print(k, B.exterior_power(k))
B.symmetric_power(2)

10
0 A1xA4(0,0,0,0,0)
1 A1xA4(1,1,0,0,0)
2 A1xA4(2,0,1,0,0) + A1xA4(0,2,0,0,0)
3 A1xA4(1,1,1,0,0) + A1xA4(3,0,0,1,0)
4 A1xA4(2,1,0,1,0) + A1xA4(4,0,0,0,1) + A1xA4(0,0,2,0,0)
5 A1xA4(1,0,1,1,0) + A1xA4(3,1,0,0,1) + A1xA4(5,0,0,0,0)
6 A1xA4(2,0,1,0,1) + A1xA4(4,1,0,0,0) + A1xA4(0,0,0,2,0)
7 A1xA4(1,0,0,1,1) + A1xA4(3,0,1,0,0)
8 A1xA4(2,0,0,1,0) + A1xA4(0,0,0,0,2)
9 A1xA4(1,0,0,0,1)
10 A1xA4(0,0,0,0,0)

A1xA4(2,2,0,0,0) + A1xA4(0,0,1,0,0)
\end{lstlisting}

\subsubsection{$SL_2\times SO_5$ on $\C^2\otimes \C^5$}
$\,$
\vspace{2mm}

\begin{lstlisting}
SO25=WeylCharacterRing("A1xB2",style="coroots")
D=SO25(1,1,0)
D.degree()
for k in range(D.degree()+1): print(k, D.exterior_power(k))
D.symmetric_power(2)

10
0 A1xB2(0,0,0)
1 A1xB2(1,1,0)
2 A1xB2(0,0,0) + A1xB2(2,0,2) + A1xB2(0,2,0)
3 A1xB2(1,1,0) + A1xB2(1,1,2) + A1xB2(3,0,2)
4 A1xB2(0,0,0) + A1xB2(2,0,2) + A1xB2(2,1,2) + A1xB2(4,1,0) + A1xB2(0,2,0) + A1xB2(0,0,4)
5 A1xB2(1,1,0) + A1xB2(1,1,2) + A1xB2(1,0,4) + A1xB2(3,0,2) + A1xB2(3,2,0) + A1xB2(5,0,0)
6 A1xB2(0,0,0) + A1xB2(2,0,2) + A1xB2(2,1,2) + A1xB2(4,1,0) + A1xB2(0,2,0) + A1xB2(0,0,4)
7 A1xB2(1,1,0) + A1xB2(1,1,2) + A1xB2(3,0,2)
8 A1xB2(0,0,0) + A1xB2(2,0,2) + A1xB2(0,2,0)
9 A1xB2(1,1,0)
10 A1xB2(0,0,0)

A1xB2(2,0,0) + A1xB2(2,2,0) + A1xB2(0,0,2)
\end{lstlisting}

\subsubsection{$SL_2\times SL_2$ on $\C^2\otimes S^4\C^2$}
$\,$
\vspace{2mm}

\begin{lstlisting}
S22=WeylCharacterRing("A1xA1", style="coroots")
G=S22(1,4)
G.degree()
for k in range(G.degree()+1): print(k, G.exterior_power(k))
G.symmetric_power(2)

10
0 A1xA1(0,0)
1 A1xA1(1,4)
2 A1xA1(0,0) + A1xA1(2,2) + A1xA1(2,6) + A1xA1(0,4) + A1xA1(0,8)
3 A1xA1(1,2) + 2*A1xA1(1,4) + A1xA1(1,6) + A1xA1(1,8) + A1xA1(1,10) + A1xA1(3,2) + A1xA1(3,6)
4 2*A1xA1(0,0) + 2*A1xA1(2,2) + A1xA1(2,4) + 2*A1xA1(2,6) + A1xA1(2,8) + A1xA1(2,10) + A1xA1(4,4) + 2*A1xA1(0,4) + A1xA1(0,6) + 2*A1xA1(0,8) + A1xA1(0,12)
5 A1xA1(1,0) + A1xA1(1,2) + 3*A1xA1(1,4) + 2*A1xA1(1,6) + 2*A1xA1(1,8) + A1xA1(1,10) + A1xA1(1,12) + A1xA1(3,2) + A1xA1(3,4) + A1xA1(3,6) + A1xA1(3,8) + A1xA1(5,0)
6 2*A1xA1(0,0) + 2*A1xA1(2,2) + A1xA1(2,4) + 2*A1xA1(2,6) + A1xA1(2,8) + A1xA1(2,10) + A1xA1(4,4) + 2*A1xA1(0,4) + A1xA1(0,6) + 2*A1xA1(0,8) + A1xA1(0,12)
7 A1xA1(1,2) + 2*A1xA1(1,4) + A1xA1(1,6) + A1xA1(1,8) + A1xA1(1,10) + A1xA1(3,2) + A1xA1(3,6)
8 A1xA1(0,0) + A1xA1(2,2) + A1xA1(2,6) + A1xA1(0,4) + A1xA1(0,8)
9 A1xA1(1,4)
10 A1xA1(0,0)

A1xA1(2,0) + A1xA1(2,4) + A1xA1(2,8) + A1xA1(0,2) + A1xA1(0,6)
\end{lstlisting}

}
\bibliographystyle{smfalpha}
\bibliography{biblio}
\end{document}